\documentclass[12pt]{article}

\usepackage[utf8]{inputenc}
\usepackage[T1]{fontenc}
\usepackage{amsmath,amssymb,amsthm}
\usepackage[a4paper,margin=2.5cm]{geometry}
\newtheorem{theorem}{Theorem}[section]
\newtheorem{lemma}[theorem]{Lemma}
\newtheorem{proposition}[theorem]{Proposition}
\newtheorem{corollary}[theorem]{Corollary}
\newtheorem{conjecture}[theorem]{Conjecture}

\theoremstyle{definition}
\newtheorem{definition}[theorem]{Definition}
\theoremstyle{remark}
\newtheorem{remark}[theorem]{Remark}

\newcommand{\C}{\mathbb{C}}
\newcommand{\R}{\mathbb{R}}
\newcommand{\dbar}{\bar\partial}
\newcommand{\Xt}{\widetilde{X}}
\newcommand{\Vol}{\operatorname{Vol}}
\newcommand{\Sh}{\mathcal S_{\rm hyp}}
\newcommand{\Bh}{\mathcal B_{\rm hyp}}
\newcommand{\Fh}{\widehat F}
\newcommand{\Gh}{\widehat G}
\newcommand{\FHS}{F_{\rm HS}}
\newcommand{\Sw}[1]{S_{\{#1\}}}
\newcommand{\Linf}[2]{\lVert #1\rVert_{L^\infty_{#2}}}

\begin{document}

\begin{center}
{\Large\bf Energy Functionals on SKT, Balanced and\\[2pt] Hermitian-Symplectic Hyperbolic Manifolds}

\bigskip
{\large Samir Marouani}\\[3pt]
{\small almarouanisamir@gmail.com}
\end{center}

\bigskip

\noindent{\small{\bf Abstract.} Dinew and Popovici introduced energy functionals on SKT, balanced and Hermitian-symplectic (H-S) manifolds whose critical points are K\"ahler metrics. We adapt them to the hyperbolic setting of Gromov and of Marouani--Popovici. We first note, as a reformulation of a theorem of Li and Zhang, that on a compact K\"ahler manifold the Aeppli class of every SKT or H-S metric is a K\"ahler class. We then restrict the functionals to cones of hyperbolic metrics, give an exact criterion for K\"ahler hyperbolicity, and introduce a defect functional and a functional on pairs whose critical points are K\"ahler hyperbolic metrics. We also show that an SKT hyperbolic metric forces a non-amenable fundamental group without any balanced metric, and we compare H-S hyperbolicity with K\"ahler hyperbolicity, in particular on surfaces.}

\bigskip

\section{Introduction}

Let $X$ be a compact complex manifold, $n=\dim_\C X\ge3$. A Hermitian metric $\omega$ is \emph{SKT} if $\partial\dbar\omega=0$, \emph{balanced} if $d\omega_{n-1}=0$ (where $\omega_p=\omega^p/p!$), and \emph{Hermitian-symplectic} (H-S) if it is the $(1,1)$-component of a real $d$-closed $2$-form. A metric that is both SKT and balanced is K\"ahler. The Fino--Vezzoni conjecture \cite{FV15} asks whether the simultaneous existence of an SKT metric and a balanced metric forces $X$ to be K\"ahler, and the Streets--Tian question \cite{ST10} whether an H-S manifold is K\"ahler.

Dinew and Popovici proposed variational approaches to both. In \cite{DP23} they define $F$ on the cone $S$ of SKT metrics and $G$ on the cone $B$ of balanced ones (through torsion forms obtained from the exact part of $\partial\omega$, resp.\ of $\omega_{n-1}$ for $\dbar$); their critical points are exactly the K\"ahler metrics. In \cite{DP20} they define an energy $\FHS$ on the H-S metrics of a fixed Aeppli class whose critical points, for $n=3$, are the K\"ahler metrics of the class.

Gromov's K\"ahler hyperbolicity \cite{Gro91} asks that a K\"ahler metric $\omega$ satisfy $\widetilde\omega=d\eta$ with $\eta$ bounded on the universal cover $\Xt$. We extended it to balanced hyperbolic manifolds in \cite{MP22} (jointly with Popovici) and to SKT hyperbolic and Gauduchon hyperbolic manifolds in \cite{Mar}. The aim of this paper is to transport the three functionals to these settings.

\medskip\noindent\textbf{Relation to previous work.} We introduced the SKT and Gauduchon hyperbolic notions in \cite{Mar}, and the balanced and divisorial ones in \cite{MP22} (jointly with Popovici). In \cite{MarC} we proved that a balanced metric together with a Hermitian metric with bounded $(\partial+\dbar)$-potentials gives a Cheeger inequality on $\Xt$, hence non-amenability of $\pi_1$ in the compact case, and in \cite{Mar26} we proved it for compact K\"ahler Gauduchon hyperbolic manifolds. H-S hyperbolicity (a closed, $d$-bounded form $\rho+\omega+\bar\rho$) was introduced by Khelifati \cite{Khe26}, who proves Kobayashi hyperbolicity. For surfaces, we showed in \cite[\S4]{Mar26} that it is equivalent to K\"ahler hyperbolicity when $h^{2,0}=0$, observed that the only missing point in general is the $d$-boundedness of the class of $h+\bar h$ ($h$ a holomorphic $2$-form), and asked whether every H-S hyperbolic manifold is K\"ahler hyperbolic \cite[Question~4.12]{Mar26}. The functionals of Dinew--Popovici had not been considered in the hyperbolic setting.

What is new here: the Aeppli formulation of the Li--Zhang theorem \cite{LZ09} and its hyperbolic consequences (\S\ref{sec:kahler}); the cones and normalisations of \S\ref{sec:cones}; the criterion, the defect $\nu$ and the functional on pairs of \S\ref{sec:penal}; the removal of the balanced hypothesis in the non-amenability statement (\S\ref{sec:amen}); the variant of H-S hyperbolicity through the minimal completion and the critical-point theorem (\S\ref{sec:HS}); and the relations between the hyperbolicity notions and the special classes of \S\ref{sec:links}.

\medskip\noindent\textbf{Nature of the results.} The critical-point statements (Theorem~\ref{thm:crit}, Theorem~\ref{thm:stationary}, Theorem~\ref{thm:pairs}, Theorem~\ref{thm:HS}(iii), Theorem~\ref{thm:surf}(i)) follow from the radial argument of \cite{DP23,DP20}; they are recorded because they identify the critical points of the functionals in the hyperbolic setting. The main new statements are Theorem~\ref{thm:amen} (non-amenability without a balanced metric), Proposition~\ref{prop:nuprod} (the defect does not vanish on non-trivial K\"ahler classes of a product of hyperbolic curves), Corollary~\ref{cor:khyp}, and Theorem~\ref{thm:surf}(ii).

\medskip\noindent\textbf{Main results.}

Our first statement concerns compact K\"ahler manifolds; in terms of cohomology classes it is a theorem of Li and Zhang on the tamed symplectic cone \cite{LZ09}, which we state for Aeppli classes (Section~\ref{sec:kahler}).

\begin{theorem}\label{thm:Kintro}
Let $X$ be a compact K\"ahler manifold. The Aeppli class of every SKT or Hermitian-symplectic metric on $X$ contains a K\"ahler metric: $\mathrm{SKT}_X=\mathrm{HS}_X=\mathcal K_X$. Consequently the energy of Dinew--Popovici attains its minimum $0$ on every Hermitian-symplectic class ($n=3$); if $X$ is SKT hyperbolic, the Aeppli class of an SKT hyperbolic metric contains a K\"ahler metric with bounded $(\partial+\dbar)$-potentials; and if $X$ is H-S hyperbolic, then $X$ is K\"ahler hyperbolic as soon as the class of $h+\bar h$ is $\widetilde d$-bounded ($h$ the holomorphic part of the completion), in particular if $h^{2,0}(X)=0$.
\end{theorem}

In the hyperbolic setting, the SKT and balanced energies of \cite{DP23} are first restricted to convex cones of hyperbolic metrics (Section~\ref{sec:cones}).

\begin{theorem}\label{thm:A}
The sets $\Sh$ of SKT hyperbolic metrics and $\Bh$ of $\omega_{n-1}$ with $\omega$ balanced hyperbolic are convex cones. There are scale-covariant invariants $\tau,\tau_B>0$ (the size of bounded primitives) such that $\Fh=F/\tau^{2n}$ and $\Gh=G/\tau_B^{2(n+1)}$ are well defined on $\Sh$, $\Bh$ and invariant under rescaling. The critical points of $F|_{\Sh}$ and $G|_{\Bh}$, and the zeros of $\Fh$, $\Gh$, are exactly the K\"ahler metrics of these cones.
\end{theorem}

We then study when a K\"ahler metric with bounded potentials is K\"ahler hyperbolic, and introduce functionals that measure this (Section~\ref{sec:penal}).

\begin{theorem}\label{thm:B}
\begin{enumerate}
\item[(i)] \emph{Criterion.} A K\"ahler metric $\omega\in\Sh$ is K\"ahler hyperbolic in Gromov's sense if and only if $\widetilde\omega=\partial a+\dbar\bar a$ for a bounded $(0,1)$-form $a$ with $\dbar a=0$.
\item[(ii)] \emph{Defect.} Let $\nu(\omega)$ be the infimum of $\|\dbar a\|_{L^\infty}$ over the bounded $(0,1)$-forms $a$ with $\widetilde\omega=\partial a+\dbar\bar a$. Then $\nu$ is scale invariant, subadditive, and vanishes on K\"ahler hyperbolic metrics; $\nu(\omega)=0$ implies that $\omega$ is K\"ahler and that $\widetilde\omega$ is in the $L^\infty$-closure of the $d$-bounded forms. The functional $\Phi=\Vol\cdot\nu^2$ is homogeneous of degree $n$, and its stationary points are exactly the metrics with $\nu=0$. They are K\"ahler hyperbolic if $\nu=0$ is realised by uniformly bounded primitives, or if $d$ has closed range on bounded $1$-forms of $\Xt$, or if the comparison map $H^2_b(\pi_1(X))\to H^2(\pi_1(X))$ is onto, for instance if $\pi_1(X)$ is word hyperbolic: in that case the stationary points of $\Phi$ are exactly the K\"ahler hyperbolic metrics.
\item[(iii)] \emph{Functional on pairs.} On the cone of pairs $(\omega,a)$ as in (ii), the functional $\mathcal E(\omega,a)=\Vol_\omega(X)\,\|\dbar a\|_{L^\infty}^2$ has as critical points exactly the pairs $(\omega,\eta^{0,1})$ with $\omega$ K\"ahler hyperbolic and $d\eta=\widetilde\omega$. So the K\"ahler hyperbolic metrics are exactly the metric components of the critical points of $\mathcal E$, with no closedness hypothesis.
\item[(iv)] \emph{Products.} On a product of two compact hyperbolic Riemann surfaces, $\nu>0$ for the K\"ahler metrics $\omega_{\Sigma_1}+\omega_{\Sigma_2}+t\kappa$ with non-zero cross term, $t>0$ small.
\end{enumerate}
\end{theorem}

For H-S metrics on $3$-folds, the energy of \cite{DP20} is compatible with hyperbolicity in the following sense (Section~\ref{sec:HS}).

\begin{theorem}\label{thm:C}
Let $\dim_\C X=3$. The property that the minimal completion of an H-S metric is $d$-bounded on $\Xt$ depends only on the Aeppli class, implies Kobayashi hyperbolicity of $X$, and on such a class the critical points of the energy of \cite{DP20} are exactly the K\"ahler hyperbolic metrics lying in the class.
\end{theorem}

Hyperbolicity also restricts the fundamental group; the following extends our results in \cite{MarC,Mar26} (Section~\ref{sec:amen}).

\begin{theorem}\label{thm:D}
If $X$ carries a Hermitian metric $\omega$ with $\widetilde\omega=\partial\alpha+\dbar\beta$, $\alpha,\beta$ bounded (in particular an SKT, H-S or K\"ahler hyperbolic metric), then $\pi_1(X)$ is non-amenable, and $\tau(\omega)\,h_S(\pi_1(X))\ge c_0/2>0$ where $h_S$ is the Cheeger constant of the group. For balanced hyperbolic metrics the same holds as soon as $X$ carries a non-zero closed positive $(1,1)$-current.
\end{theorem}

On surfaces, the comparison between H-S hyperbolicity and K\"ahler hyperbolicity reduces to a statement on cohomology classes (Section~\ref{sec:surf}).

\begin{theorem}\label{thm:Eintro}
Let $X$ be a compact K\"ahler manifold (for instance a compact complex surface carrying an H-S metric), and $W_X\subset H^2(X,\R)$ the subspace of classes with $\widetilde d$-bounded lift. Then $X$ is K\"ahler hyperbolic iff $\mathcal K_X\cap W_X\ne\emptyset$, and $X$ is H-S hyperbolic (Khelifati) iff $\mathcal K_X\cap\pi(W_X)\neq\emptyset$, where $\pi$ is the Hodge projection onto $H^{1,1}$. Hence the two notions coincide whenever $W_X$ is stable under the Weil operator, e.g.\ if $h^{2,0}=0$, for products of hyperbolic curves, and for aspherical $X$ with $\pi_1$ satisfying (BC).
\end{theorem}

\medskip\noindent\textbf{Further results.} In \S\ref{sec:FV} we formulate hyperbolic versions of the Fino--Vezzoni and Streets--Tian questions. In \S\ref{sec:links} we collect the relations between the hyperbolicity notions (a hierarchy and five equivalent formulations of the gap between SKT and K\"ahler hyperbolicity), show that these questions are vacuous for manifolds with a rational curve (in particular twistor spaces) and settle the first of them for the Fujiki class $\mathcal C$, and normalise the pair functional of \cite{DP23}. In \S\ref{sec:L2} we record what survives of Gromov's $L^2$ spectral gap away from the K\"ahler case.

\section{Preliminaries}

\subsection{The functionals of Dinew--Popovici}\label{subsec:DP}

Throughout, $\omega_p:=\omega^p/p!$. Let $S$ be the set of SKT metrics and $B$ the set of forms $\omega_{n-1}$ with $\omega$ balanced; both are open convex cones \cite{DP23}. For $\omega\in S$ let $P_\omega$ be the $L^2_\omega$-orthogonal projection of $3$-forms onto $\operatorname{Im}d$ and $\rho_\omega$ the unique $2$-form with $d\rho_\omega=P_\omega(\partial\omega)$ and $\rho_\omega\in\operatorname{Im}d^\star_\omega$. For a balanced $\omega$, let $\Gamma_{\omega_{n-1}}$ be the unique $(n-1,n-2)$-form with $\dbar\Gamma=P''(\omega_{n-1})$ ($P''$ the projection onto $\operatorname{Im}\dbar$) and $\Gamma\in\operatorname{Im}\dbar^\star_\omega$. Put
\[
F(\omega)=\|\rho_\omega\|^2_\omega,\qquad G(\omega_{n-1})=\|\Gamma_{\omega_{n-1}}\|^2_\omega .
\]

We shall use the following results of \cite{DP23}.

\begin{theorem}\label{thm:DP23}
(i) $F(\omega)=0$ iff $\omega$ is K\"ahler; $G(\omega_{n-1})=0$ iff $\omega$ is K\"ahler.
(ii) $F(\lambda\omega)=\lambda^nF(\omega)$ and $G(\lambda\omega_{n-1})=\lambda^{\frac{n+1}{n-1}}G(\omega_{n-1})$ for $\lambda>0$.
(iii) For $\gamma\in\ker\partial\dbar$ real of type $(1,1)$, $\frac{d}{dt}\big|_0F(\omega+t\gamma)$ exists; for $\gamma=\omega$ it equals $nF(\omega)$, and $\frac{d}{dt}\big|_0G((1+t)\omega_{n-1})=\frac{n+1}{n-1}G(\omega_{n-1})$.
(iv) $\omega\in S$ is a critical point of $F$ iff $\omega$ is K\"ahler; $\omega_{n-1}\in B$ is a critical point of $G$ iff $\omega$ is K\"ahler.
(v) (Proposition~6.1) If $\omega$ is SKT and $\gamma$ is balanced, $\langle\!\langle\dbar\omega,\dbar\gamma\rangle\!\rangle_\gamma=0$.
\end{theorem}

\subsection{Hyperbolicity}\label{subsec:hyp}

For $\pi:\Xt\to X$ the universal cover and $\varphi$ a form on $X$, write $\widetilde\varphi=\pi^*\varphi$. For a Hermitian metric $\omega$ on $X$ set $\Linf{\beta}{\omega}=\sup_{\Xt}|\beta|_{\widetilde\omega}$. Since $X$ is compact, finiteness of this norm does not depend on $\omega$; such forms are \emph{bounded}. A form $\varphi$ is \emph{$\widetilde d$-bounded} if $\widetilde\varphi=d\beta$ with $\beta$ bounded.

\begin{itemize}
\item A K\"ahler metric $\omega$ is \emph{K\"ahler hyperbolic} \cite{Gro91} if $\omega$ is $\widetilde d$-bounded.
\item An SKT metric $\omega$ is \emph{SKT hyperbolic} \cite{Mar} if $\widetilde\omega=\partial\alpha+\dbar\beta$ with $\alpha$ a bounded $(0,1)$-form and $\beta$ a bounded $(1,0)$-form. Since $\omega$ is real, one may take $\beta=\bar\alpha$ (replace $(\alpha,\beta)$ by $a=\tfrac12(\alpha+\bar\beta)$ and $\bar a$). SKT hyperbolic manifolds are Kobayashi hyperbolic and contain no rational curve \cite[Thm.~3.5, Prop.~3.8]{Mar}.
\item A balanced metric $\omega$ is \emph{balanced hyperbolic} \cite{MP22} if $\omega_{n-1}$ is $\widetilde d$-bounded.
\end{itemize}

A K\"ahler hyperbolic metric is both SKT and balanced hyperbolic: if $\widetilde\omega=d\eta$, $\eta$ real, then $\widetilde\omega=\partial\eta^{0,1}+\dbar\eta^{1,0}$ and $\widetilde\omega_{n-1}=\tfrac1{n-1}d(\eta\wedge\widetilde\omega_{n-2})$.

\section{SKT and H-S Aeppli classes on K\"ahler manifolds}\label{sec:kahler}

In this section $X$ is a compact K\"ahler manifold of dimension $n\ge2$ and $\omega_K$ is a fixed K\"ahler form. Since $X$ satisfies the $\partial\dbar$-lemma, $H^{1,1}_A(X,\R)=H^{1,1}_{BC}(X,\R)=H^{1,1}(X,\R)$, and we denote by $\mathcal K_X$ the K\"ahler cone. We write $\mathrm{SKT}_X$ and $\mathrm{HS}_X$ for the sets of Aeppli classes of SKT, resp.\ H-S, metrics.

A \emph{compatible $(2,0)$-form} for an H-S metric $\omega$ is a $(2,0)$-form $\beta$ with $\partial\beta=0$ and $\dbar\beta=-\partial\omega$; the \emph{completion} $\Omega_\beta=\beta+\omega+\bar\beta$ is then real and $d$-closed.

The following is the Aeppli-class formulation of a theorem of Li and Zhang \cite[Cor.~3.2]{LZ09}; we give a direct proof.

\begin{theorem}\label{thm:K}
Let $X$ be a compact K\"ahler manifold and $\omega$ an SKT or H-S metric on $X$. Then the Aeppli class $\{\omega\}_A$ is a K\"ahler class: there is a K\"ahler metric $\omega_c$ with $\omega_c-\omega\in\operatorname{Im}\partial+\operatorname{Im}\dbar$. In other words
\[
\mathrm{SKT}_X=\mathrm{HS}_X=\mathcal K_X .
\]
\end{theorem}

\begin{lemma}\label{lem:SKTtoHS}
On a compact K\"ahler manifold, every SKT metric is H-S.
\end{lemma}

\begin{proof}
Let $\omega$ be SKT. The $(2,1)$-form $\partial\omega$ is $\partial$-exact and $d$-closed ($d\partial\omega=\dbar\partial\omega=-\partial\dbar\omega=0$). By the $\partial\dbar$-lemma it is $\partial\dbar$-exact: $\partial\omega=\partial\dbar\psi$ with $\psi$ a $(1,0)$-form. Put $\beta=\partial\psi$. Then $\partial\beta=0$ and $\dbar\beta=\dbar\partial\psi=-\partial\dbar\psi=-\partial\omega$.
\end{proof}

To prove it, we first replace the completion of an H-S metric by one without harmonic $(2,0)$-part.

\begin{lemma}\label{lem:red}
Let $\omega$ be H-S with compatible form $\beta$, and let $\Omega_\beta=\Omega_h+d\kappa$ be the Hodge decomposition with respect to $\omega_K$, with $\kappa=\kappa^{1,0}+\kappa^{0,1}$ a real $1$-form and $\Omega_h=h+c_h+\bar h$, where $h$ is a holomorphic (hence closed) $(2,0)$-form and $c_h$ a harmonic real $(1,1)$-form. Then
\[
\beta=h+\partial\kappa^{1,0},\qquad \omega=c_h+\partial\kappa^{0,1}+\dbar\kappa^{1,0},
\]
the form $\beta':=\beta-h=\partial\kappa^{1,0}$ is again a compatible $(2,0)$-form, and its completion is
\[
\Omega':=\beta'+\omega+\bar\beta'=c_h+d\kappa .
\]
In particular $\{\omega\}_A=[c_h]=:c\in H^{1,1}(X,\R)$.
\end{lemma}

\begin{proof}
On a compact K\"ahler manifold the harmonic part of a closed form splits into harmonic forms of pure type, so the decomposition is as stated. Comparing the $(2,0)$ and $(1,1)$ components of $\Omega_\beta=h+c_h+\bar h+d\kappa$ gives the two identities (note $(d\kappa)^{2,0}=\partial\kappa^{1,0}$ and $(d\kappa)^{1,1}=\partial\kappa^{0,1}+\dbar\kappa^{1,0}$). Since $\partial h=\dbar h=0$, $\beta'$ is compatible, and $\Omega'=\Omega_\beta-h-\bar h=c_h+d\kappa$. Finally $\omega-c_h\in\operatorname{Im}\partial+\operatorname{Im}\dbar$, so $\{\omega\}_A=\{c_h\}_A$, which is $[c_h]$ in $H^{1,1}(X,\R)$.
\end{proof}

For this reduced completion we obtain the positivity needed in the Demailly--P\u{a}un criterion.

\begin{lemma}\label{lem:num}
In the situation of Lemma~\ref{lem:red}, let $Y\subset X$ be an irreducible analytic subset of dimension $p$, $f:\widetilde Y\to X$ a resolution of $Y$ (so $\widetilde Y$ is a compact complex manifold of dimension $p$ and $f$ is generically an immersion). Then for every $0\le k\le p$,
\[
\int_{\widetilde Y}f^*c^{\,k}\wedge f^*\omega_K^{\,p-k}>0 .
\]
\end{lemma}

\begin{proof}
Since $f^*\Omega'-f^*c_h=d(f^*\kappa)$ and all forms involved are closed ($\omega_K$ is closed), Stokes on $\widetilde Y$ gives
\[
\int_{\widetilde Y}f^*c^{\,k}\wedge f^*\omega_K^{\,p-k}=\int_{\widetilde Y}(f^*\Omega')^k\wedge f^*\omega_K^{\,p-k}.
\]
Only the $(p,p)$-component of the integrand contributes. Write $\Omega'=\beta'+\omega+\bar\beta'$ with $\beta'$ of type $(2,0)$. The component of bidegree $(k,k)$ of $(\Omega')^k$ is
\[
\sum_{0\le a\le k/2}\frac{k!}{a!\,a!\,(k-2a)!}\ \beta'^{\,a}\wedge\bar\beta'^{\,a}\wedge\omega^{k-2a}.
\]
Each form $\beta'^{\,a}\wedge\overline{\beta'^{\,a}}$ is a weakly positive $(2a,2a)$-form (the product of a $(2a,0)$-form and its conjugate, $i^{(2a)^2}=1$), and $\omega^{k-2a}\wedge\omega_K^{p-k}$ is strongly positive, so every term is a weakly positive $(p,p)$-form after pulling back by $f$ (\cite[Ch.~III, Prop.~1.11]{Dem97}). Hence the integral is at least the term $a=0$:
\[
\int_{\widetilde Y}f^*\omega^{k}\wedge f^*\omega_K^{\,p-k}>0,
\]
which is positive because $\omega,\omega_K>0$ and $f$ is an immersion at a generic point.
\end{proof}

\begin{proof}[Proof of Theorem~\ref{thm:K}]
By Lemma~\ref{lem:SKTtoHS} we may assume $\omega$ is H-S. Let $c=\{\omega\}_A\in H^{1,1}(X,\R)$ as in Lemma~\ref{lem:red}. By Demailly--P\u{a}un \cite[Thm.~0.1]{DPa04}, $\mathcal K_X$ is a connected component of the set $\mathcal P$ of classes $\alpha\in H^{1,1}(X,\R)$ with $\int_Y\alpha^p>0$ for every irreducible analytic subset $Y$ of dimension $p$ (the integral being computed on a resolution). For $s\in[0,1]$ put $c_s=(1-s)[\omega_K]+s\,c$. Then
\[
\int_{\widetilde Y}f^*c_s^{\,p}=\sum_{k=0}^p\binom pk(1-s)^{p-k}s^k\int_{\widetilde Y}f^*c^{\,k}\wedge f^*\omega_K^{\,p-k}>0
\]
by Lemma~\ref{lem:num}, since all coefficients are non-negative and those of $k=0$ and $k=p$ are positive for $s\in[0,1]$ (not both vanishing). So the segment $\{c_s\}$ lies in $\mathcal P$; it is connected and contains $[\omega_K]\in\mathcal K_X$, hence $c\in\mathcal K_X$.

Let $\omega_c$ be a K\"ahler form in $c$. Then $\omega_c-c_h$ is real, $d$-closed of type $(1,1)$ and $d$-exact, hence $\omega_c-c_h=i\partial\dbar\varphi$ by the $\partial\dbar$-lemma, and $\omega_c-\omega=i\partial\dbar\varphi-\partial\kappa^{0,1}-\dbar\kappa^{1,0}\in\operatorname{Im}\partial+\operatorname{Im}\dbar$.
\end{proof}

\begin{remark}
(1) In the language of symplectic geometry, the completion $\Omega_\beta$ of an H-S metric is a symplectic form taming $J$, and Theorem~\ref{thm:K} says that the $(1,1)$-component of its class is a K\"ahler class. This is contained in the theorem of Li and Zhang that, for a K\"ahler manifold, the cone of classes of $J$-taming symplectic forms is $\mathcal K_X+(H^{2,0}\oplus H^{0,2})_\R$ \cite[Cor.~3.2]{LZ09}; for $n=2$ see also \cite[Prop.~4.6, Lemma~4.5]{Mar26}. The proof above is a direct argument based on Demailly--P\u{a}un; it gives the statement for Aeppli classes, namely $\mathrm{SKT}_X=\mathrm{HS}_X=\mathcal K_X$, SKT metrics being H-S on K\"ahler manifolds (Lemma~\ref{lem:SKTtoHS}). (2) The choice of the completion $\beta'$ with vanishing harmonic $(2,0)$-component removes all terms in $h$, which is what makes the argument work in every dimension.
\end{remark}

\subsection{Consequences for the variational problems}

Theorem~\ref{thm:K} gives the existence of minimisers for the energies of \cite{DP20,DP23}.

\begin{corollary}\label{cor:min}
Let $X$ be a compact K\"ahler manifold. (i) On every Aeppli class $\{\omega_0\}_A$ of an H-S metric, the energy $\FHS$ of \cite{DP20} (for $n=3$) attains its minimum $0$, at the K\"ahler metrics of the class; its critical points are exactly these metrics. (ii) The SKT functional $F$ of \cite{DP23} on $S$ attains its minimum $0$, and $\Fh$ and $\Gh$ attain $0$ whenever the cones $\Sh$, resp.\ $\Bh$, contain a K\"ahler metric.
\end{corollary}

\begin{proof}
(i) Theorem~\ref{thm:K} gives a K\"ahler metric in the class; it has $\FHS=0$ and is critical (Theorem~\ref{thm:DP20}). (ii) K\"ahler metrics have $F=0$.
\end{proof}

We now draw the consequences for hyperbolicity on K\"ahler manifolds.

\begin{corollary}\label{cor:khyp}
Let $X$ be a compact K\"ahler manifold.
\begin{enumerate}
\item[(a)] If $X$ is SKT hyperbolic, with SKT hyperbolic metric $\omega$, then the K\"ahler metric $\omega_c$ of Theorem~\ref{thm:K} has bounded $(\partial+\dbar)$-potentials: $\omega_c\in\Sh\cap\{\text{K\"ahler}\}$, and $F|_{\Sh}$ attains its infimum $0$, hence so does $\Fh$.
\item[(b)] Let $\omega$ be H-S hyperbolic in the sense of Khelifati, with compatible $\beta$ such that $\Omega_\beta$ is $\widetilde d$-bounded, and write $[\Omega_\beta]=[h]+c+[\bar h]$ as in Lemma~\ref{lem:red}. Then $c$ is a K\"ahler class, and a (any) K\"ahler metric $\omega_c$ in $c$ is K\"ahler hyperbolic if and only if the real class $[h+\bar h]\in H^2(X,\R)$ is $\widetilde d$-bounded. In particular, if $h^{2,0}(X)=0$, then $X$ is K\"ahler hyperbolic.
\item[(c)] ($n=3$) If $X$ is minimally H-S hyperbolic (Definition~\ref{def:HShyp}), then $X$ is K\"ahler hyperbolic: every K\"ahler metric in the Aeppli class is K\"ahler hyperbolic.
\end{enumerate}
\end{corollary}

\begin{proof}
(a) By Theorem~\ref{thm:K}, $\omega_c=\omega+\partial\bar u+\dbar u$ with $u$ a smooth $(1,0)$-form on $X$, whose lift is bounded; hence $\widetilde\omega_c=\partial(a+\widetilde{\bar u})+\dbar\overline{(a+\widetilde{\bar u})}$ with $a$ the bounded potential of $\widetilde\omega$.

(b) By Theorem~\ref{thm:K} and Lemma~\ref{lem:red}, $c$ is K\"ahler. We have $\Omega_\beta=\Omega'+(h+\bar h)$ with $\Omega'=c_h+d\kappa$. Since $\Omega_\beta$ is $\widetilde d$-bounded, $\Omega'$ is $\widetilde d$-bounded iff $h+\bar h$ is. As $d\kappa$ and $\omega_c-c_h=i\partial\dbar\varphi=d(i\dbar\varphi)$ have smooth (hence bounded on $\Xt$) primitives, $\Omega'$ is $\widetilde d$-bounded iff $\omega_c$ is. If $h^{2,0}(X)=0$ then $h=0$.

(c) For $n=3$ and the minimal completion $\omega^\sharp$, Theorem~\ref{thm:DP20}(e) applied to $\omega$ and $\omega_c$ gives $\omega_c=\omega_c^\sharp=\omega^\sharp+d(\eta+\bar\eta)$ with $\eta$ smooth. So $\omega_c$ is $\widetilde d$-bounded iff $\omega^\sharp$ is.
\end{proof}

\begin{remark}
Corollary~\ref{cor:khyp}(b) extends our result \cite[Cor.~4.10]{Mar26} to all dimensions in the K\"ahler case and identifies the missing point we observed in \cite[Remark~4.11]{Mar26} for $n\ge3$: it is the $\widetilde d$-boundedness of the class of $h+\bar h$. Part (a) is the hyperbolic Fino--Vezzoni statement (C1) of Conjecture~\ref{conj:FV} for K\"ahler manifolds, without the balanced hypothesis.
\end{remark}

In particular, Gromov's $L^2$ theory applies to every K\"ahler SKT hyperbolic manifold.

\begin{corollary}\label{cor:L2K}
Let $X$ be a compact K\"ahler manifold which is SKT hyperbolic. Then $X$ carries a K\"ahler metric $\omega_c$ with $\widetilde\omega_c=\partial\alpha+\dbar\beta$, $\alpha,\beta$ bounded, and for this metric:
\begin{enumerate}
\item[(i)] $\widetilde\Delta_{\omega_c}$ has a spectral gap at $0$ on $L^2$ forms of degree $p\ne n$, and there is no non-zero $L^2$ harmonic form of degree $p\ne n$ on $\Xt$ \cite[Thm.~3.20, Cor.~3.21]{Mar};
\item[(ii)] $(-1)^n\chi(X)=b^n_{(2)}\ge0$ (Atiyah's $L^2$-index theorem);
\item[(iii)] $\pi_1(X)$ is non-amenable and the Cheeger constant of $(\Xt,\widetilde\omega_c)$ is positive (Theorem~\ref{thm:amen} with $T=\omega_c^{n-1}$, and Brooks' theorem);
\item[(iv)] $X$ is Kobayashi hyperbolic and contains no rational curve \cite[Thm.~3.5, Prop.~3.8]{Mar}.
\end{enumerate}
\end{corollary}

\begin{proof}
Corollary~\ref{cor:khyp}(a) gives $\omega_c$. Then (i) is \cite{Mar}, (ii) follows from (i) and $\chi(X)=\sum_p(-1)^pb^p_{(2)}$, (iii) from Theorem~\ref{thm:amen}, and (iv) from \cite{Mar}.
\end{proof}

In other words, on a K\"ahler manifold SKT hyperbolicity is equivalent to the existence of a K\"ahler metric with bounded $(\partial+\dbar)$-potentials, and Gromov's $L^2$ theory then applies in full. The remaining question is whether such a metric is K\"ahler hyperbolic.

Let $V_X\subset H^2(X,\R)$ be the space of classes with $\widetilde d$-bounded lifts and $V_A\subset H^{1,1}_A(X,\R)$ the space of Aeppli classes with $(\partial+\dbar)$-bounded lifts. On a compact K\"ahler manifold, Theorem~\ref{thm:K} shows that the SKT hyperbolic classes form the cone $\mathcal K_X\cap V_A$, while the K\"ahler hyperbolic classes form $\mathcal K_X\cap V_X\cap H^{1,1}$. We do not know whether these two cones coincide, i.e.\ whether $V_A=V_X\cap H^{1,1}(X,\R)$ on $\mathcal K_X$; by Proposition~\ref{prop:obstruction} the obstruction is a holomorphic closed $(2,0)$-form $\sigma$ on $\Xt$ for which $\sigma+\bar\sigma$ would have to be shown $\widetilde d$-bounded.

\subsection{A test case: products of hyperbolic Riemann surfaces}\label{subsec:product}

Let $X=\Sigma_1\times\Sigma_2$ be a product of compact Riemann surfaces of genus $\ge2$, so $\Xt=\mathbb H\times\mathbb H$ with the product of the hyperbolic metrics and $\Gamma=\Gamma_1\times\Gamma_2$. Let $u_i$ be a non-zero holomorphic $1$-form on $\Sigma_i$ and $F_i$ a primitive of $\widetilde u_i$ on $\mathbb H$; then $F_i\circ g=F_i+P_i(g)$ for $g\in\Gamma_i$, where $P_i:\Gamma_i\to\C$ is the period homomorphism, whose image spans $\C$ over $\R$ (a non-zero holomorphic form cannot have all periods on a real line). The area class of each factor is $\widetilde d$-bounded ($\omega_{\mathbb H}=d(dx/y)$ with $|dx/y|=1$).

On a product of hyperbolic Riemann surfaces, cross classes show that K\"ahler hyperbolicity is not a property of every K\"ahler class.

\begin{proposition}\label{prop:cross}
A class $c\in H^2(X,\R)$ is $\widetilde d$-bounded if and only if its K\"unneth component in $H^1(\Sigma_1,\R)\otimes H^1(\Sigma_2,\R)$ vanishes. Consequently $V_X\cap H^{1,1}(X,\R)$ is the plane spanned by the two area classes, while $\dim H^{1,1}(X,\R)=2+2g_1g_2$ and the K\"ahler cone is open. In particular the K\"ahler hyperbolic classes form a cone with empty interior in $\mathcal K_X$.
\end{proposition}

\begin{proof}
($\Leftarrow$) $H^2(X)=H^2(\Sigma_1)\oplus H^1\otimes H^1\oplus H^2(\Sigma_2)$ and the two outer summands are spanned by pullbacks of the area classes, which are $\widetilde d$-bounded.
($\Rightarrow$) Let $\alpha=\sum\lambda_{ij}\xi_1^i\wedge\xi_2^j$ with $\xi_k^i$ closed real $1$-forms on $\Sigma_k$ representing a basis of $H^1(\Sigma_k,\R)$, and suppose $\widetilde\alpha=d\eta$ with $|\eta|\le B$. Write $\widetilde\xi_k^i=df^i_k$ with $f^i_k\circ g=f^i_k+P^i_k(g)$. Fix $g\in\Gamma_1$, $h\in\Gamma_2$, points $x_0,y_0$, paths $c_1$ from $x_0$ to $gx_0$ and $c_2$ from $y_0$ to $hy_0$ of lengths $L_1,L_2$, and let $I_n$ (resp.\ $J_m$) be the concatenation of $n$ translates $c_1,gc_1,\dots$ (resp.\ $m$ translates of $c_2$). The map $R:[0,1]^2\to\Xt$ parametrising $I_n\times J_m$ satisfies, by Stokes,
\[
\int_{I_n\times J_m}\widetilde\alpha=\oint_{\partial R}\eta,\qquad\Bigl|\oint\eta\Bigr|\le 2B(nL_1+mL_2),
\]
while, since $\widetilde\alpha$ restricted to $I\times J$ is a sum of products,
\[
\int_{I_n\times J_m}\widetilde\alpha=\sum_{ij}\lambda_{ij}\bigl(nP^i_1(g)\bigr)\bigl(mP^j_2(h)\bigr)=nm\,\lambda\bigl(P_1(g),P_2(h)\bigr),
\]
where $\lambda$ is the bilinear form $(v,w)\mapsto\sum\lambda_{ij}v^iw^j$. If some $\lambda_{ij}\ne0$ then, as the periods of the basis separate the classes in $H_1$, there are $g,h$ with $\lambda(P_1(g),P_2(h))\ne0$, and $n=m\to\infty$ contradicts $nm|\lambda(\cdot,\cdot)|\le2B(nL_1+mL_2)$.
\end{proof}

Hence Kähler hyperbolicity is far from being a property of all K\"ahler classes. Consider now the real closed $(1,1)$-form $\kappa=u_1\wedge\bar u_2+\bar u_1\wedge u_2$ on $X$: its class is a non-zero cross class and, for small $t>0$, $\omega_t=\omega_{\Sigma_1}+\omega_{\Sigma_2}+t\kappa$ is a K\"ahler metric with $\widetilde d$-unbounded class (Proposition~\ref{prop:cross}). Since $\omega_{\Sigma_i}$ are $\widetilde d$-bounded, $\omega_t$ has bounded $(\partial+\dbar)$-potentials if and only if $\widetilde\kappa$ does. This is a decisive test case for the equality of the cones $\mathcal K_X\cap V_A$ and $\mathcal K_X\cap V_X\cap H^{1,1}$: if $\widetilde\kappa$ is $(\partial+\dbar)$-bounded, they differ.

For the cross form $\kappa$ below, bounded $(\partial+\dbar)$-potentials would force the following condition.

\begin{proposition}\label{prop:nec}
Suppose $\widetilde\kappa=\partial a+\dbar\bar a$ with $a$ a bounded $(0,1)$-form on $\mathbb H\times\mathbb H$. Then there is a holomorphic function $S$ on $\mathbb H\times\mathbb H$ and a constant $B$ such that, for all $x,x'\in\mathbb H$ and $y,y'\in\mathbb H$,
\begin{multline*}
\Bigl|\operatorname{Re}\Bigl[\bigl(F_1(x)-F_1(x')\bigr)\overline{\bigl(F_2(y)-F_2(y')\bigr)}\\
+S(x,y)-S(x',y)-S(x,y')+S(x',y')\Bigr]\Bigr|\ \le\ B\bigl(d(x,x')+d(y,y')\bigr).
\end{multline*}
\end{proposition}

\begin{proof}
Put $\eta=a+\bar a$ (real, bounded, $|\eta|\le B$). Then $d\eta=\widetilde\kappa+\sigma+\bar\sigma$ with $\sigma=\partial\bar a$ a $(2,0)$-form, and $\partial\bar\partial\bar a=\partial\widetilde\kappa=0$ shows $\bar\partial\sigma=0$: $\sigma=s\,dz_1\wedge dz_2$ with $s$ holomorphic, and we let $S$ be a holomorphic function with $\partial^2S/\partial z_1\partial z_2=s$. For geodesic segments $I$ from $x'$ to $x$ and $J$ from $y'$ to $y$, Stokes on the rectangle $I\times J$ gives $|\int_{I\times J}d\eta|\le2B(|I|+|J|)$, and
\[
\int_{I\times J}\widetilde\kappa=2\operatorname{Re}\bigl[\Delta F_1\overline{\Delta F_2}\bigr],\qquad
\int_{I\times J}(\sigma+\bar\sigma)=2\operatorname{Re}\bigl[S(x,y)-S(x',y)-S(x,y')+S(x',y')\bigr].\qedhere
\]
\end{proof}

Whether such an $S$ exists is left open here. The equivariance $F_i\circ g=F_i+P_i(g)$ suggests that it does not (an equivariant candidate would have to satisfy a twisted cocycle identity incompatible with a real period lattice spanning $\C$), but we do not have a proof. If no such $S$ exists, the cross classes are neither $\widetilde d$-bounded nor $(\partial+\dbar)$-bounded, which is consistent with $V_A\cap H^{1,1}=V_X\cap H^{1,1}$ on this example.

\section{The SKT and balanced hyperbolic cones}\label{sec:cones}

\begin{definition}\label{def:cones}
Let $V\subset C^\infty_{1,1}(X,\R)$ be the space of forms $\alpha$ with $\widetilde\alpha=\partial a+\dbar\bar a$, $a$ a bounded $(0,1)$-form. Let $W\subset C^\infty_{n-1,n-1}(X,\R)$ be the space of $\Omega$ with $\widetilde\Omega=d\Theta$, $\Theta$ a bounded real $(2n-3)$-form. Put $\Sh=S\cap V$ and $\Bh=B\cap W$.
\end{definition}

\begin{proposition}\label{prop:cone}
$V$ and $W$ are vector spaces, so $\Sh$ and $\Bh$ are convex cones, relatively open in $V$, resp.\ $W$.
\end{proposition}

\begin{proof}
Linear combinations of primitives are primitives, and boundedness does not depend on the reference metric. $S$ and $B$ are open convex cones \cite{DP23}.
\end{proof}

\begin{definition}
For $\omega\in\Sh$ and $\omega_{n-1}\in\Bh$ put
\[
\tau(\omega)=\inf\bigl\{\Linf{a}{\omega}:\widetilde\omega=\partial a+\dbar\bar a\bigr\},\qquad
\tau_B(\omega_{n-1})=\inf\bigl\{\Linf{\Theta}{\omega}:\widetilde\omega_{n-1}=d\Theta\bigr\}.
\]
\end{definition}

\begin{lemma}\label{lem:hom}
$\tau(\lambda\omega)=\lambda^{1/2}\tau(\omega)$ and $\tau_B(\lambda\omega_{n-1})=\lambda^{\frac1{2(n-1)}}\tau_B(\omega_{n-1})$.
\end{lemma}

\begin{proof}
The pointwise norm of a $(p,q)$-form for $c\,\omega$ is $c^{-(p+q)/2}$ times that for $\omega$, and primitives of $\lambda\widetilde\omega$ are the $\lambda a$: $|\lambda a|_{\lambda\omega}=\lambda^{1/2}|a|_\omega$. For the balanced case, $\lambda\omega_{n-1}=(\lambda^{1/(n-1)}\omega)_{n-1}$ and $\Theta$ has degree $2n-3$: $|\lambda\Theta|_{\lambda^{1/(n-1)}\omega}=\lambda^{1-\frac{2n-3}{2(n-1)}}|\Theta|_\omega=\lambda^{\frac1{2(n-1)}}|\Theta|_\omega$.
\end{proof}

We need to know that the primitives of $\widetilde\omega$ cannot be arbitrarily small.

\begin{lemma}\label{lem:pos}
Let $\omega$ be a Hermitian metric on $X$. If $\widetilde\omega=\partial a+\dbar\bar a$ with $a$ bounded, then $\Linf{a}{\omega}\ge c(X,\omega)>0$; if $\widetilde\omega_{n-1}=d\Theta$ with $\Theta$ bounded, then $\Linf{\Theta}{\omega}\ge c'(X,\omega)>0$. In particular $\tau,\tau_B>0$.
\end{lemma}

\begin{proof}
Work on $\Xt$, omitting tildes. Since $a\wedge\omega_{n-1}$ has bidegree $(n-1,n)$, $d(a\wedge\omega_{n-1})=\partial a\wedge\omega_{n-1}-a\wedge\partial\omega_{n-1}$, and similarly for $\bar a$. With $\omega\wedge\omega_{n-1}=n\,\omega_n$,
\[
n\,\omega_n=d\bigl((a+\bar a)\wedge\omega_{n-1}\bigr)+a\wedge\partial\omega_{n-1}+\bar a\wedge\dbar\omega_{n-1}.
\]
Fix $x_0\in\Xt$, $R\ge1$ and the Lipschitz cut-off $\chi=\min(1,\max(0,R+1-d(x_0,\cdot)))$, so $|d\chi|\le1$, $\chi=1$ on $B_R$, $\operatorname{supp}\chi\subset\overline{B_{R+1}}$. With $C_0=\sup|\omega_{n-1}|$, $K=\sup|\partial\omega_{n-1}|$ (finite by compactness of $X$), Stokes gives
\[
n\Vol(B_R)\le n\!\int\chi\,\omega_n\le\Linf{a}{\omega}\bigl(2C_0(\Vol B_{R+1}-\Vol B_R)+2K\Vol B_{R+1}\bigr).
\]
The Ricci curvature of $\widetilde\omega$ is bounded below, so Bishop--Gromov gives $\Vol B_{R+1}\le c_1\Vol B_R$ for $R\ge1$. Dividing by $\Vol B_R$: $n\le\Linf{a}{\omega}(2C_0(c_1-1)+2Kc_1)$. For $\Theta$, use $n\omega_n=\omega\wedge d\Theta=d(\omega\wedge\Theta)-d\omega\wedge\Theta$ and $K=\sup|d\omega|$.
\end{proof}

\begin{definition}
On $\Sh$ and $\Bh$ define $\Fh(\omega)=F(\omega)/\tau(\omega)^{2n}$ and $\Gh(\omega_{n-1})=G(\omega_{n-1})/\tau_B(\omega_{n-1})^{2(n+1)}$.
\end{definition}

The exponents are the homogeneity degrees: $\tau^{2n}$ has degree $n$ and $\tau_B^{2(n+1)}$ has degree $\frac{n+1}{n-1}$.

The cones $\Sh$, $\Bh$ and the invariants $\tau,\tau_B$ give the following precise form of Theorem~\ref{thm:A}; its critical-point part is the radial argument of \cite{DP23} on a convex cone.

\begin{theorem}\label{thm:crit}
\begin{enumerate}
\item[(i)] $\Fh,\Gh$ are well defined, nonnegative and invariant under rescaling; $\Fh(\omega)=0$ iff $\omega$ is K\"ahler, $\Gh(\omega_{n-1})=0$ iff $\omega$ is K\"ahler.
\item[(ii)] $\omega\in\Sh$ is a critical point of $F|_{\Sh}$ (derivative zero along all $\gamma\in V$) iff $\omega$ is K\"ahler. $\omega_{n-1}\in\Bh$ is a critical point of $G|_{\Bh}$ (along all $\Omega\in W$) iff $\omega$ is K\"ahler.
\item[(iii)] A K\"ahler hyperbolic metric lies in $\Sh$ with $\omega_{n-1}\in\Bh$, and is a global minimiser of $F$ and $G$.
\end{enumerate}
\end{theorem}

\begin{proof}
(i) By Lemma~\ref{lem:pos}, $\tau,\tau_B>0$; use Theorem~\ref{thm:DP23}(i),(ii) and Lemma~\ref{lem:hom}. (ii) Every $\alpha\in V$ satisfies $\partial\dbar\widetilde\alpha=\partial\dbar\partial a=-\partial\partial\dbar a=0$, so $V\subset\ker\partial\dbar$ and Theorem~\ref{thm:DP23}(iii) applies along $\gamma\in V$. Since $\omega\in V$, the radial direction $\gamma=\omega$ is admissible and $\frac d{dt}|_0F((1+t)\omega)=nF(\omega)$ by Theorem~\ref{thm:DP23}(iii). If $\omega$ is critical, $F(\omega)=0$, so $\omega$ is K\"ahler. Conversely K\"ahler metrics minimise $F\ge0$. The balanced case uses $\Omega=\omega_{n-1}\in W$. (iii) \S\ref{subsec:hyp} and (ii).
\end{proof}

\begin{remark}
The hyperbolicity enters through the domain, and the radial argument needs convexity of the cone (Proposition~\ref{prop:cone}). The critical points are the K\"ahler metrics of $\Sh$ (resp.\ $\Bh$); whether these are K\"ahler hyperbolic in Gromov's sense is the subject of the next section. For $\Fh$ the radial argument gives nothing (degree $0$) and $\tau$ is not known to be differentiable, so we only have: $\Fh$ attains its infimum $0$ exactly on K\"ahler metrics.
\end{remark}

\section{K\"ahler hyperbolicity: an exact criterion and a defect functional}\label{sec:penal}

We first give an exact criterion for a K\"ahler metric to be K\"ahler hyperbolic.

\begin{proposition}\label{prop:criterion}
A metric $\omega\in\Sh$ is K\"ahler hyperbolic in Gromov's sense iff it admits a bounded $(0,1)$-form $a$ with $\widetilde\omega=\partial a+\dbar\bar a$ and $\dbar a=0$.
\end{proposition}

\begin{proof}
If $\dbar a=0$ then $\partial\bar a=\overline{\dbar a}=0$, so $d(a+\bar a)=\widetilde\omega$ and $a+\bar a$ is bounded (and $d\widetilde\omega=0$). Conversely if $\widetilde\omega=d\eta$, $\eta$ real bounded, take $a=\eta^{0,1}$: $\dbar a=(d\eta)^{0,2}=0$.
\end{proof}

The obstruction to the criterion can be described as follows.

\begin{proposition}\label{prop:obstruction}
Let $\omega\in\Sh$ be K\"ahler and $a$ admissible, i.e.\ $\widetilde\omega=\partial a+\dbar\bar a$ with $a$ bounded. Then $\sigma:=\partial\bar a$ is a holomorphic closed $(2,0)$-form on $\Xt$ and $d(a+\bar a)=\widetilde\omega+\sigma+\bar\sigma$. Hence $\omega$ is K\"ahler hyperbolic iff $\sigma+\bar\sigma=d\mu$ for a bounded real $1$-form $\mu$.
\end{proposition}

\begin{proof}
$0=\partial\widetilde\omega=\partial\dbar\bar a$ gives $\dbar\sigma=-\partial\dbar\bar a=0$, and $\partial\sigma=0$. If $\sigma+\bar\sigma=d\mu$, then $\widetilde\omega=d(a+\bar a-\mu)$; conversely, if $\widetilde\omega=d\eta$, then $\sigma+\bar\sigma=d(a+\bar a-\eta)$.
\end{proof}

We measure the failure of the criterion by the following defect and functional.

\begin{definition}\label{def:nu}
For a Hermitian metric $\omega$ on $X$ put
\begin{gather*}
\nu(\omega)=\inf\Bigl\{\Linf{\dbar a}{\omega}:\ a\ \text{a smooth bounded $(0,1)$-form on }\Xt,\ \widetilde\omega=\partial a+\dbar\bar a\Bigr\}\in[0,\infty],\\
\Phi(\omega)=\Vol_\omega(X)\,\nu(\omega)^2,
\end{gather*}
where $\Linf{\dbar a}{\omega}$ may be $+\infty$ for an individual $a$, and $\inf\emptyset=+\infty$.
\end{definition}

If $\nu(\omega)<\infty$ then $\omega\in\Sh$, since $\partial\dbar\widetilde\omega=\partial\dbar\partial a=-\partial\partial\dbar a=0$. In other words $\nu$ is the size of the obstruction $\dbar a$ in the criterion of Proposition~\ref{prop:criterion}, minimised over all bounded primitives, and without any normalisation of $\Linf{a}{\omega}$ (such as $\Linf{a}{\omega}\le M\Vol_\omega(X)^{1/2n}$, which gives the functional $\Phi_M$ below).

The defect $\nu$ has the following properties.

\begin{proposition}\label{prop:nu}
\begin{enumerate}
\item[(i)] \emph{Scale invariance.} $\nu(\lambda\omega)=\nu(\omega)$ and $\Phi(\lambda\omega)=\lambda^n\Phi(\omega)$ for $\lambda>0$.
\item[(ii)] \emph{Subadditivity.} $\nu(\omega_1+\omega_2)\le\nu(\omega_1)+\nu(\omega_2)$.
\item[(iii)] \emph{Upper bounds.} If $\omega$ is K\"ahler hyperbolic then $\nu(\omega)=0$. If $\dim_\C X=3$ and $\omega$ is minimally H-S hyperbolic, then $\nu(\omega)\le\Linf{\rho^{2,0}_\omega}{\omega}<\infty$.
\item[(iv)] \emph{Vanishing.} If $\nu(\omega)=0$ then $\omega$ is K\"ahler, and $\widetilde\omega$ lies in the $L^\infty$-closure of $\{dw:\ w\ \text{a bounded real $1$-form with $dw$ bounded}\}$, i.e.\ its class in the reduced $L^\infty$ cohomology of $\Xt$ is zero.
\end{enumerate}
\end{proposition}

\begin{proof}
(i) The primitives of $\lambda\widetilde\omega$ are the $\lambda a$, and the pointwise norm of a $(0,2)$-form for $\lambda\omega$ is $\lambda^{-1}$ times that for $\omega$, so $\Linf{\dbar(\lambda a)}{\lambda\omega}=\lambda\cdot\lambda^{-1}\Linf{\dbar a}{\omega}$. Since $\Vol_{\lambda\omega}=\lambda^n\Vol_\omega$, $\Phi(\lambda\omega)=\lambda^n\Phi(\omega)$.

(ii) If $a_i$ is a primitive for $\omega_i$, then $a_1+a_2$ is a primitive for $\omega_1+\omega_2$, bounded because boundedness does not depend on the metric. The norm of a $(0,2)$-form decreases when the metric increases, so $\Linf{\dbar(a_1+a_2)}{\omega_1+\omega_2}\le\Linf{\dbar a_1}{\omega_1}+\Linf{\dbar a_2}{\omega_2}$. Take the infimum.

(iii) If $\widetilde\omega=d\eta$ with $\eta$ real bounded, take $a=\eta^{0,1}$: $\dbar a=(d\eta)^{0,2}=0$. In the minimally H-S hyperbolic case Lemma~\ref{lem:types} gives $\widetilde{\omega}=\partial a+\dbar\bar a$ and $\dbar a=\widetilde{\rho^{0,2}_\omega}$, which is bounded as the lift of a smooth form on the compact $X$, with $|\rho^{0,2}_\omega|=|\rho^{2,0}_\omega|$.

(iv) Let $a_k$ be bounded with $\widetilde\omega=\partial a_k+\dbar\bar a_k$ and $\Linf{\dbar a_k}{\omega}\to0$. Then $\partial\widetilde\omega=\partial\dbar\bar a_k=-\dbar\,\partial\bar a_k=-\dbar\,\overline{\dbar a_k}$. For a compactly supported test form $\varphi$ of bidegree $(n-2,n-1)$, $\bigl|\int\partial\widetilde\omega\wedge\varphi\bigr|=\bigl|\int\overline{\dbar a_k}\wedge\dbar\varphi\bigr|\le\Linf{\dbar a_k}{\omega}\,\|\dbar\varphi\|_{L^1}\to0$. Hence $\partial\widetilde\omega=0$, so $d\widetilde\omega=0$ ($\omega$ is real), and $\omega$ is K\"ahler. Moreover $w_k=a_k+\bar a_k$ is a bounded real $1$-form with $dw_k=\widetilde\omega+\dbar a_k+\overline{\dbar a_k}$, which is bounded for $k$ large and tends to $\widetilde\omega$ in $L^\infty$.
\end{proof}

The $a_k$ in (iv) need not be uniformly bounded, so the weak-$*$ compactness argument is not available; this is the whole difficulty, and the two hypotheses below are exactly what removes it. For $M>0$ put
\[
\nu_M(\omega)=\inf\Bigl\{\Linf{\dbar a}{\omega}:\widetilde\omega=\partial a+\dbar\bar a,\ \Linf{a}{\omega}\le M\Vol_\omega(X)^{\frac1{2n}}\Bigr\}\ \ge\ \nu(\omega),
\]
and let $\mathcal K_M$ be the set of K\"ahler metrics with $\widetilde\omega=d\eta$, $\eta$ real, $\Linf{\eta^{0,1}}{\omega}\le M\Vol_\omega(X)^{1/2n}$; $\bigcup_M\mathcal K_M$ is the set of K\"ahler hyperbolic metrics. Let $E$ be the space of bounded smooth real $1$-forms $w$ on $\Xt$ with $dw$ bounded. We say that $\Xt$ satisfies \emph{(CR)} if $d(E)$ is closed in the space of bounded $2$-forms for the $L^\infty$ norm. Condition (CR) is a closed-range statement for $d$ on bounded $1$-forms; it is related, through the closed range theorem, to a linear isoperimetric inequality for $1$-cycles of $\Xt$ in the spirit of Gromov. We use (CR) only as stated.

A bounded primitive in $L^\infty$ can always be replaced by a smooth bounded one, by the standard regularisation of de Rham \cite[\S15]{dR55}; we record the statement in the form in which it is used.

\begin{lemma}\label{lem:reg}
Let $\alpha$ be a smooth closed $k$-form on $\Xt$ that is the lift of a form on $X$, and let $\eta\in L^\infty$ be a $(k-1)$-form with $d\eta=\alpha$ in the sense of distributions. Then there is a smooth bounded $(k-1)$-form $\eta'$ with $d\eta'=\alpha$ and $\|\eta'\|_{L^\infty}\le C\bigl(\|\eta\|_{L^\infty}+\|\alpha\|_{L^\infty}\bigr)$, where $C$ depends only on $X$ and the metric.
\end{lemma}

\begin{proof}
Cover $X$ by finitely many open sets evenly covered by $\pi$ and contained in coordinate charts, and lift them to a $\Gamma$-invariant locally finite cover of $\Xt$ of bounded multiplicity. De Rham's construction, carried out with this cover, gives operators $R$ and $A$ on forms, finite sums of operators supported in single charts, with the following properties: $R\eta$ is smooth for every $\eta\in L^\infty$, $A$ maps smooth forms to smooth forms, $\mathrm{Id}-R=dA+Ad$, and $R,A$ are bounded on $L^\infty$ (each local piece is one of finitely many fixed bounded operators, and the multiplicity of the cover is bounded). From $\mathrm{Id}-R=dA+Ad$ one gets $dR=Rd$. Put $\eta'=R\eta+A\alpha$. Then $d\eta'=R\,d\eta+dA\alpha=R\alpha+(\alpha-R\alpha-Ad\alpha)=\alpha$, since $d\alpha=0$. The form $\eta'$ is smooth, and bounded with the stated estimate.
\end{proof}

The stationary points of $\Phi$ can then be described as follows.

\begin{theorem}\label{thm:stationary}
Call $\omega$ with $\Phi(\omega)<\infty$ \emph{stationary} if $\liminf_{t\downarrow0}\frac{\Phi(\omega+t\gamma)-\Phi(\omega)}{t}\ge0$ for every smooth real $(1,1)$-form $\gamma$ with $\omega+t\gamma>0$ for small $t>0$ (every local minimiser is stationary).
\begin{enumerate}
\item[(i)] $\omega$ is stationary $\iff$ $\nu(\omega)=0$ $\iff$ $\omega$ is a global minimiser of $\Phi$ (with $\Phi=0$).
\item[(ii)] Such an $\omega$ is K\"ahler, and every K\"ahler hyperbolic metric is of this type.
\item[(iii)] Let $\omega$ be a metric with $\nu(\omega)=0$. If $\nu_M(\omega)=0$ for some $M$, then $\omega\in\mathcal K_{M'}$ for some $M'$ depending on $M$, $X$ and $\omega$. If $\Xt$ satisfies \textup{(CR)}, then $\omega$ is K\"ahler hyperbolic. In both cases the stationary points of $\Phi$ are exactly the K\"ahler hyperbolic metrics (of bounded type $M$ in the first case).
\end{enumerate}
\end{theorem}

\begin{proof}
(i) If $\omega$ is stationary, take $\gamma=-\omega$: $\Phi((1-t)\omega)=(1-t)^n\Phi(\omega)$ by Proposition~\ref{prop:nu}(i), so the difference quotient tends to $-n\Phi(\omega)\ge0$, hence $\Phi(\omega)=0$ and $\nu(\omega)=0$ because $\Vol_\omega(X)>0$. If $\Phi(\omega)=0$, then $\omega$ is a global minimiser of $\Phi\ge0$, hence stationary.

(ii) Proposition~\ref{prop:nu}(iv) and (iii).

(iii) Suppose $\nu_M(\omega)=0$: there are $a_k$ with $\widetilde\omega=\partial a_k+\dbar\bar a_k$, $\Linf{a_k}{\omega}\le M\Vol^{1/2n}$, $\Linf{\dbar a_k}{\omega}\to0$. By weak-$*$ compactness in $L^\infty$, $a_k\rightharpoonup a$ with the same bound; the linear equations pass to the limit in distributions, so $\dbar a=0$ and $\partial a+\dbar\bar a=\widetilde\omega$. Then $\eta=a+\bar a$ satisfies $d\eta=\widetilde\omega$ and $\eta^{0,1}=a$ has the stated size. This yields a primitive $\eta\in L^\infty$ with $\|\eta\|_{L^\infty}\le2M\Vol^{1/2n}$; by Lemma~\ref{lem:reg} it can be replaced by a smooth bounded primitive $\eta'$, with $\|\eta'^{0,1}\|_{L^\infty}\le C(M\Vol^{1/2n}+\|\widetilde\omega\|_{L^\infty})$, so $\omega\in\mathcal K_{M'}$. Under (CR): with $w_k$ as in Proposition~\ref{prop:nu}(iv), $w_k\in E$ for $k$ large and $dw_k\to\widetilde\omega$ in $L^\infty$, so $\widetilde\omega\in\overline{d(E)}=d(E)$, i.e.\ $\widetilde\omega=dw$ with $w$ bounded. The last assertion follows from (i), (ii) and the converse in Proposition~\ref{prop:nu}(iii).
\end{proof}

\begin{remark}
(1) The functional $\Phi$ contains no term $F$: on a K\"ahler metric $F=0$, and off the K\"ahler metrics the radial argument already forces $\nu=0$, hence K\"ahler, at a stationary point. The functional $\Phi_M=F+\Vol\,\nu_M^2$ is recovered by the first part of (iii); its parameter $M$ is genuine, while $\nu$ has none.

(2) The converse of Proposition~\ref{prop:nu}(iv) is not available. A bounded $w$ with $dw$ close to $\widetilde\omega$ in $L^\infty$ gives a primitive $a=w^{0,1}$ with $\dbar a=(dw)^{0,2}$ small, but $\partial a+\dbar\bar a=(dw)^{1,1}$ equals $\widetilde\omega$ only approximately, whereas the definition of $\nu$ requires it exactly. So we obtain only $\nu=0\Rightarrow$ reduced class $0$.

(3) By Hahn--Banach, the reduced class of $\widetilde\omega$ is non-zero if and only if some functional of $(L^\infty)^*$ vanishes on $d(E)$ and not on $\widetilde\omega$. These are F\o lner-type functionals (Banach limits of averages over large flat pieces), which is the mechanism used in the next proposition.

(4) $\nu$ is not smooth, and we have no first-variation formula for $\Phi$; the proof of Theorem~\ref{thm:stationary} uses only the directions $\pm\omega$.
\end{remark}

When $X$ is aspherical and $\pi_1(X)$ satisfies the bounded cohomology condition (BC), the defect characterises K\"ahler hyperbolicity completely.

\begin{proposition}\label{prop:bc}
Assume that the comparison map $H^2_b(\pi_1(X);\R)\to H^2(\pi_1(X);\R)$ is surjective \textup{(BC)}. By Mineyev \cite{Min01} this holds if $\pi_1(X)$ is word hyperbolic. Then for every Hermitian metric $\omega$ on $X$,
\[
\nu(\omega)=0\iff\omega\ \text{is K\"ahler hyperbolic}.
\]
Consequently, if \textup{(BC)} holds, the stationary points of $\Phi$ (Theorem~\ref{thm:stationary}) are exactly the K\"ahler hyperbolic metrics, and they are the global minimisers of $\Phi$.
\end{proposition}

\begin{proof}
``$\Leftarrow$'' is Proposition~\ref{prop:nu}(iii). Conversely let $\nu(\omega)=0$. By Proposition~\ref{prop:nu}(iv), $\omega$ is K\"ahler and there are bounded smooth real $1$-forms $w_k$ with $dw_k\to\widetilde\omega$ in $L^\infty$.

\emph{Step 1: $\widetilde\omega$ is exact.} Let $S$ be a smooth singular $2$-cycle in $\Xt$. By Stokes, $\int_S dw_k=0$, and $\bigl|\int_S(\widetilde\omega-dw_k)\bigr|\le\Linf{\widetilde\omega-dw_k}{\omega}\operatorname{mass}(S)\to0$. So all periods of the closed form $\widetilde\omega$ vanish, and $\widetilde\omega$ is exact by de Rham's theorem.

\emph{Step 2: the class of $\omega$ comes from $\pi_1(X)$.} Step~1 says that $[\omega]\in H^2(X;\R)$ lies in the kernel of $H^2(X;\R)\to H^2(\Xt;\R)$. Since $\Xt$ is simply connected, the Cartan--Leray spectral sequence of $\Xt\to X$ has $E_2^{p,1}=H^p(\pi_1(X);H^1(\Xt))=0$, so this kernel is the image of $H^2(\pi_1(X);\R)\to H^2(X;\R)$. Write $[\omega]=c^*\alpha$, $c:X\to B\pi_1(X)$ the classifying map.

\emph{Step 3: boundedness.} By \textup{(BC)}, $\alpha$ is represented by a bounded cocycle. By the argument of Gromov \cite[\S2]{Gro91}, the lift to $\Xt$ of a closed form on the compact manifold $X$ whose class is the pull-back of a bounded class of $\pi_1(X)$ is $d$ of a bounded form. So $\widetilde\omega=d\eta$ with $\eta$ bounded (and real, after taking the real part), i.e.\ $\omega$ is K\"ahler hyperbolic. The last assertion follows from Theorem~\ref{thm:stationary}(i).
\end{proof}

This removes both (CR) and the uniform bound for a large class of manifolds, and gives a functional on \emph{metrics alone} whose critical points are exactly the K\"ahler hyperbolic ones: it applies to every $X$ with word hyperbolic fundamental group. It does not touch the gap between SKT hyperbolicity and K\"ahler hyperbolicity: for a K\"ahler SKT hyperbolic metric the form $\widetilde\omega$ need not be exact on $\Xt$ a priori, since $\widetilde\omega=d(a+\bar a)-(\sigma+\bar\sigma)$.

We do not know whether a metric with $\nu(\omega)=0$ is always K\"ahler hyperbolic, without (CR), (BC) or a uniform bound on the primitives; equivalently, whether the stationary points of $\Phi$ are always the K\"ahler hyperbolic metrics.

\subsection*{A functional on pairs whose critical points are exactly the K\"ahler hyperbolic metrics}\label{subsec:pairs}

The obstruction to an exact statement for $\Phi$ is that the infimum defining $\nu$ need not be attained. The remedy is to treat the bounded primitive as an unknown, like the metric. Let
\begin{multline*}
\mathcal L=\bigl\{(\gamma,b):\ \gamma\ \text{a smooth real $(1,1)$-form on }X,\\ b\ \text{a smooth bounded $(0,1)$-form on }\Xt,\ \widetilde\gamma=\partial b+\dbar\bar b\bigr\},
\end{multline*}
a real vector space, and $\mathcal C=\{(\omega,a)\in\mathcal L:\ \omega>0\}$, a convex cone. Since $X$ is compact, for $(\omega,a)\in\mathcal C$ and every $v\in\mathcal L$ one has $(\omega,a)+tv\in\mathcal C$ for small $t>0$. Put
\[
\mathcal E(\omega,a)=\Vol_\omega(X)\,\Linf{\dbar a}{\omega}^2\in[0,\infty] .
\]
By the computation in Proposition~\ref{prop:nu}(i), $\mathcal E(\lambda\omega,\lambda a)=\lambda^n\mathcal E(\omega,a)$. A pair $p\in\mathcal C$ with $\mathcal E(p)<\infty$ is called \emph{critical} if $\liminf_{t\downarrow0}\frac{\mathcal E(p+tv)-\mathcal E(p)}t\ge0$ for every $v\in\mathcal L$.

To avoid the closure issue, we use a functional on pairs; by the radial argument its critical points are exactly the K\"ahler hyperbolic metrics.

\begin{theorem}\label{thm:pairs}
The critical points of $\mathcal E$ on $\mathcal C$ are exactly the pairs $(\omega,a)$ such that $\omega$ is K\"ahler hyperbolic and $a=\eta^{0,1}$ for a smooth bounded real $1$-form $\eta$ with $d\eta=\widetilde\omega$. They are the global minimisers of $\mathcal E$ (value $0$). Consequently the set of K\"ahler hyperbolic metrics is exactly the image of the critical set of $\mathcal E$ under $(\omega,a)\mapsto\omega$, and a metric $\omega$ is K\"ahler hyperbolic if and only if some $(\omega,a)\in\mathcal C$ is critical.
\end{theorem}

\begin{proof}
Let $p=(\omega,a)$ be critical. Since $\mathcal L$ is a vector space, $v=-p\in\mathcal L$ is admissible, and $\mathcal E((1-t)p)=(1-t)^n\mathcal E(p)$, so the difference quotient tends to $-n\,\mathcal E(p)\ge0$. Hence $\mathcal E(p)=0$, i.e.\ $\dbar a=0$ (so also $\partial\bar a=\overline{\dbar a}=0$). Put $\eta=a+\bar a$: it is real, smooth and bounded, and $d\eta=\partial a+\dbar\bar a=\widetilde\omega$, with $\eta^{0,1}=a$. Thus $\omega$ is K\"ahler hyperbolic.

Conversely, let $\omega$ be K\"ahler hyperbolic with $\widetilde\omega=d\eta$, $\eta$ real, smooth and bounded, and put $a=\eta^{0,1}$. Comparing types in $d\eta=\widetilde\omega$, which is of type $(1,1)$, gives $\widetilde\omega=\partial a+\dbar\bar a$ and $\dbar a=(d\eta)^{0,2}=0$. So $(\omega,a)\in\mathcal C$ and $\mathcal E(\omega,a)=0$. Since $\mathcal E\ge0$, this is a global minimum, hence critical. The remaining assertions follow.
\end{proof}

\begin{remark}
(1) Unlike Theorem~\ref{thm:stationary}(iii), no closedness hypothesis such as (CR), no uniform bound on the primitives and no regularity point is needed: the primitive is part of the unknown, so there is nothing to extract by compactness. The price is that the variable is the pair; the metric component of every critical point is K\"ahler hyperbolic, and every K\"ahler hyperbolic metric occurs. The fibre of the critical set over $\omega$ is the set of $\eta^{0,1}$ with $\eta$ a bounded real primitive of $\widetilde\omega$.

(2) Adding the term $F(\omega)$ of \cite{DP23} changes nothing: at a critical pair $\dbar a=0$ forces $\widetilde\omega=d(a+\bar a)$, so $\omega$ is K\"ahler and $F=0$ (compare Theorem~\ref{thm:crit}). The functional $\mathcal E$ is the version of $F$ adapted to the hyperbolic problem in which the torsion is replaced by the $(0,2)$-obstruction $\dbar a$ of Proposition~\ref{prop:obstruction}.

(3) $\mathcal E$ is related to $\Phi$ by $\Phi(\omega)=\inf_a\mathcal E(\omega,a)$. In particular: \emph{if $\omega$ is stationary for $\Phi$ and the infimum defining $\nu(\omega)$ is attained, then $\omega$ is K\"ahler hyperbolic.} Indeed $\nu(\omega)=0$ by Theorem~\ref{thm:stationary}(i), and an attaining $a$ has $\dbar a=0$. The infimum is the distance, in $L^\infty$, from $\dbar a_0$ to the subspace $\dbar Z$, where $Z$ is the space of bounded $(0,1)$-forms $b$ with $\partial b+\dbar\bar b=0$; it is attained as soon as $\dbar Z$ is weak-$*$ closed (a minimising sequence is bounded in $L^\infty$, so has a weak-$*$ convergent subsequence).

(4) The functional $\mathcal E$ is not differentiable, and the notion of critical point is the one-sided one used for $\Phi$; the proof only uses the radial direction.
\end{remark}

\subsection*{The product test case}

Let $X=\Sigma_1\times\Sigma_2$ and $\omega_t=\omega_{\Sigma_1}+\omega_{\Sigma_2}+t\kappa$ be as in \S\ref{subsec:product}, with $t>0$ small so that $\omega_t$ is K\"ahler.

\begin{proposition}\label{prop:nuprod}
For every small $t>0$, $\nu(\omega_t)>0$ (possibly $+\infty$), hence $\Phi(\omega_t)>0$. More precisely, there is no sequence of bounded real $1$-forms $w_k$ with $dw_k$ bounded and $dw_k\to\widetilde\omega_t$ in $L^\infty$; in particular the class of $\widetilde\omega_t$ in the reduced $L^\infty$ cohomology of $\mathbb H\times\mathbb H$ is non-zero.
\end{proposition}

\begin{proof}
Choose $g\in\Gamma_1$, $h\in\Gamma_2$ with $\kappa_0:=2\operatorname{Re}\bigl(P_1(g)\overline{P_2(h)}\bigr)\ne0$: this is possible because the image of $P_2$ spans $\C$ over $\R$, so it is not contained in the real line $\{w:\operatorname{Re}(P_1(g)\bar w)=0\}$ (take $g$ with $P_1(g)\ne0$). With the notation of Proposition~\ref{prop:cross}, let $R_n=I_n\times J_n$. Then $\int_{R_n}\widetilde\kappa=2\operatorname{Re}[\Delta F_1\overline{\Delta F_2}]=n^2\kappa_0$. The deck transformations $(g^i,h^j)$ are isometries of $\widetilde\omega_t$ and $R_n$ is the union of $n^2$ of their images of $R_1$, so $\operatorname{area}_{\omega_t}(R_n)=n^2A_t$ with $A_t=\operatorname{area}_{\omega_t}(R_1)$, and $\operatorname{length}(\partial R_n)=n\ell_t$ for a constant $\ell_t$.

The forms $\widetilde\omega_{\Sigma_i}$ are $d$ of bounded forms (Proposition~\ref{prop:cross} and \S\ref{subsec:product}), say $\widetilde\omega_{\Sigma_1}+\widetilde\omega_{\Sigma_2}=d\xi$ with $\xi$ bounded. Let $a$ be any bounded $(0,1)$-form with $\widetilde\omega_t=\partial a+\dbar\bar a$ and $\dbar a$ bounded (if there is none, $\nu(\omega_t)=\infty$). Put $w=a+\bar a$ and $\beta=\dbar a+\overline{\dbar a}$, so that $dw=\widetilde\omega_t+\beta$ and
\[
t\,\widetilde\kappa=d(w-\xi)-\beta .
\]
Integrating over $R_n$ and using Stokes,
\[
t\,n^2|\kappa_0|\le\bigl(\Linf{w}{\omega_t}+\Linf{\xi}{\omega_t}\bigr)\,n\ell_t+C\,\Linf{\dbar a}{\omega_t}\,n^2A_t ,
\]
with $C$ a dimensional constant. Dividing by $n^2$ and letting $n\to\infty$ gives $\Linf{\dbar a}{\omega_t}\ge t|\kappa_0|/(CA_t)$. Taking the infimum over $a$, $\nu(\omega_t)\ge t|\kappa_0|/(CA_t)>0$.

Suppose now that $w_k$ are bounded real $1$-forms with $dw_k$ bounded and $dw_k\to\widetilde\omega_t$ in $L^\infty$. Since $t\widetilde\kappa=\widetilde\omega_t-d\xi=d(w_k-\xi)-(dw_k-\widetilde\omega_t)$, the same integration over $R_n$ gives
\[
t\,n^2|\kappa_0|\le\bigl(\Linf{w_k}{\omega_t}+\Linf{\xi}{\omega_t}\bigr)\,n\ell_t+C\,\Linf{dw_k-\widetilde\omega_t}{\omega_t}\,n^2A_t .
\]
Dividing by $n^2$ and letting first $n\to\infty$ and then $k\to\infty$ gives $t|\kappa_0|\le0$, a contradiction.
\end{proof}

Thus the K\"ahler metrics $\omega_t$ are not stationary points of $\Phi$, even though it is unknown whether they lie in $\Sh$ (Proposition~\ref{prop:nec}): the functional detects the cross class without that information. This is stronger than Proposition~\ref{prop:cross}, since it excludes $\widetilde\omega_t$ from the \emph{closure} of the $d$-bounded forms.

\section{Non-amenability and a Cheeger-type inequality}\label{sec:amen}

The cones $\Sh$ and $\Bh$ may a priori be empty. We proved non-amenability of $\pi_1(X)$ for hyperbolic compact manifolds in \cite[Thm.~1.1]{MarC} for a manifold carrying a balanced metric and a metric with bounded $(\partial+\dbar)$-potentials, and in \cite[Lemma~5.2, Cor.~5.3]{Mar26} for compact K\"ahler Gauduchon hyperbolic manifolds; both pair the potentials with a closed positive form ($\omega_B^{n-1}$, resp.\ $\omega_K$). Here we show that in the compact case the closed positive form can be replaced by an arbitrary closed positive current, which always exists, so that no balanced or K\"ahler metric is needed. Taking $T=\omega_B^{n-1}$ recovers the compact case of our \cite[Thm.~1.1]{MarC}. The argument combines the existence of closed positive currents on $X$ (Hahn--Banach), the bounded primitives of $\widetilde\omega$, and a F\o lner-type cut-off on $\Xt$ (Gromov's isoperimetric argument). It is a quantitative form of the non-existence of $L^1$ closed positive currents on $\Xt$ \cite[Prop.~3.15]{Mar}: that statement concerns currents with finite mass, while $\Gamma$-invariant ones always have infinite mass on $\Xt$, and what survives for them is a boundary-to-volume inequality.

\begin{lemma}\label{lem:current}
Every compact complex manifold $X$ carries a non-zero real $d$-closed positive current $T$ of bidegree $(n-1,n-1)$.
\end{lemma}

\begin{proof}
Let $E=C^\infty_{1,1}(X,\R)$ (Fr\'echet), $P\subset E$ the open convex cone of positive definite forms, and $U=\{\partial\bar u+\dbar u:\ u\in C^\infty_{1,0}(X)\}\subset E$ the (real) subspace of Aeppli-exact forms. We claim $U\cap P=\emptyset$. If $\omega_1=\partial\bar u+\dbar u>0$, put $a=\bar u$ and $\eta=a+\bar a$ (real). Then $d\eta=\omega_1+\sigma+\bar\sigma$ with $\sigma=\partial\bar a$ of type $(2,0)$, and by bidegree
\[
(d\eta)^n=\sum_{j}c_j\,\sigma^j\wedge\bar\sigma^j\wedge\omega_1^{\,n-2j},\qquad c_j>0 .
\]
Each term is a positive form ($\sigma^j\wedge\overline{\sigma^j}$ is weakly positive and $\omega_1$ is strongly positive), and the term $j=0$ is $\omega_1^n>0$, so $\int_X(d\eta)^n>0$; but $(d\eta)^n=d(\eta\wedge(d\eta)^{n-1})$, so the integral is $0$, a contradiction (this is the argument of \cite[Lemma~2.6]{Mar}). By the Hahn--Banach separation theorem for the open convex set $P$ and the subspace $U$, there is a continuous linear $\ell\ne0$ on $E$ with $\ell|_U=0$ and $\ell>0$ on $P$. Then $T:=\ell$ is a real current of bidegree $(n-1,n-1)$, positive (by continuity $\ell\ge0$ on semi-positive forms), non-zero, and $\langle T,\partial\bar u+\dbar u\rangle=0$ for all $u$ means $\partial T=\dbar T=0$.
\end{proof}

Let $\Gamma=\pi_1(X)$, $S\subset\Gamma$ the finite symmetric set $\{s:\ sK\cap K\ne\emptyset\}$ where $K\subset\Xt$ is a compact set with $\Gamma K=\Xt$ (so $S$ generates $\Gamma$), and for a finite $F\subset\Gamma$ put $\partial_SF=\{\gamma\in F:\ \gamma s\notin F\text{ for some }s\in S\}$. The Cheeger constant is $h_S(\Gamma)=\inf_F|\partial_SF|/|F|$; $\Gamma$ is amenable iff $h_S(\Gamma)=0$.

Hyperbolicity forces the fundamental group to be large, even without a balanced metric.

\begin{theorem}\label{thm:amen}
Let $\omega$ be a Hermitian metric on $X$ with $\widetilde\omega=\partial\alpha+\dbar\beta$, $\alpha$ a bounded $(0,1)$-form and $\beta$ a bounded $(1,0)$-form on $\Xt$ (e.g.\ $\omega$ SKT hyperbolic). Let $T\neq0$ be a closed positive $(n-1,n-1)$-current on $X$ (Lemma~\ref{lem:current}). Then there is $c_0=c_0(X,\omega,T)>0$ such that for every finite non-empty $F\subset\Gamma$,
\[
\frac{|\partial_SF|}{|F|}\ \ge\ \frac{c_0}{\Linf{\alpha}{\omega}+\Linf{\beta}{\omega}} .
\]
In particular $\Gamma$ is non-amenable, and for $\omega\in\Sh$,
\[
\tau(\omega)\,h_S(\Gamma)\ \ge\ c_0/2>0 .
\]
\end{theorem}

\begin{proof}
Write $\widetilde T$ for the lift of $T$ (closed, positive, $\Gamma$-invariant) and $\mu=\widetilde T\wedge\widetilde\omega$ for its $\Gamma$-invariant trace measure. Since $\widetilde T$ is positive, $|\xi\wedge\widetilde T|\le C_n|\xi|_{\widetilde\omega}\,\mu$ for any form $\xi$ of degree $1$ or $2n-3$ (coefficients are dominated by the trace measure).

\emph{Exactness.} Put $\Xi=(\alpha+\beta)\wedge\widetilde T$ (a current with measure coefficients). Since $d\widetilde T=0$, $d\Xi=d(\alpha+\beta)\wedge\widetilde T$. By bidegree, only the $(1,1)$-components of $d\alpha,d\beta$ meet $\widetilde T$ (the $(0,2)$ and $(2,0)$ components give $(n-1,n+1)$ and $(n+1,n-1)$), so $d\Xi=(\partial\alpha+\dbar\beta)\wedge\widetilde T=\widetilde\omega\wedge\widetilde T$.

\emph{Cut-offs.} Choose $\varphi\in C^\infty_c(\Xt)$, $\varphi\ge0$ with $\sum_{\gamma\in\Gamma}\varphi\circ\gamma^{-1}\equiv1$ and $\operatorname{supp}\varphi\subset K$, and set $\chi_F=\sum_{\gamma\in F}\varphi\circ\gamma^{-1}$. By $\Gamma$-invariance of $\widetilde\omega\wedge\widetilde T$ and $\sum\varphi\circ\gamma^{-1}=1$,
\[
\int\chi_F\,\widetilde\omega\wedge\widetilde T=|F|\,m',\qquad m':=\int_X\omega\wedge T>0 .
\]
Since $d\bigl(\sum_{\gamma\in\Gamma}\varphi\circ\gamma^{-1}\bigr)=0$, $d\chi_F\ne0$ at $x$ forces $x\in\gamma K\cap\gamma'K$ with $\gamma\in F$, $\gamma'\notin F$, hence $\gamma'=\gamma s$, $s\in S$, so $\operatorname{supp}d\chi_F\subset\bigcup_{\gamma\in\partial_SF}\gamma K$, and $|d\chi_F|\le L:=|S|\sup|d\varphi|$.

\emph{Stokes.} $|F|m'=\int\chi_F\,d\Xi=-\int d\chi_F\wedge\Xi$, hence
\[
|F|\,m'\le C_n(\Linf{\alpha}{\omega}+\Linf{\beta}{\omega})\,L\,|\partial_SF|\,\mu(K).
\]
This is the inequality with $c_0=m'/(C_nL\mu(K))$. If $\omega\in\Sh$ take $\alpha=a$, $\beta=\bar a$ and let $\Linf{a}{\omega}\to\tau(\omega)$.
\end{proof}

\begin{corollary}\label{cor:amen}
If $X$ carries an SKT hyperbolic metric, or a minimally H-S hyperbolic metric (Section~\ref{sec:HS}), or a K\"ahler hyperbolic metric, then $\pi_1(X)$ is non-amenable. In particular $\pi_1(X)$ is infinite, has exponential growth, and is not virtually solvable. Conversely, if $\pi_1(X)$ is amenable (e.g.\ finite, abelian, nilpotent), then $\Sh=\emptyset$, and all the functionals of Sections~\ref{sec:cones}--\ref{sec:HS} on SKT or minimally H-S hyperbolic metrics are vacuous.
\end{corollary}

\begin{proof}
For minimally H-S hyperbolic metrics use Lemma~\ref{lem:types}; for K\"ahler hyperbolic ones, \S\ref{subsec:hyp}. Non-amenable groups have exponential growth and contain no solvable subgroup of finite index.
\end{proof}

The same argument works for balanced hyperbolic metrics.

\begin{proposition}\label{prop:amenbal}
Let $\omega$ be balanced hyperbolic, $\widetilde\omega_{n-1}=d\Theta$ with $\Theta$ bounded, and suppose $X$ carries a non-zero closed positive $(1,1)$-current $S_0$. Then the same inequality holds with $\Linf{\alpha}{\omega}+\Linf{\beta}{\omega}$ replaced by $\Linf{\Theta}{\omega}$, and $\pi_1(X)$ is non-amenable. If $\pi_1(X)$ is amenable, then $X$ carries no non-zero closed positive $(1,1)$-current, hence (Hahn--Banach, as in Lemma~\ref{lem:current}) a positive definite Aeppli-exact $(n-1,n-1)$-form.
\end{proposition}

\begin{proof}
Same proof with $\Xi=\Theta\wedge\widetilde S_0$, $d\Xi=\widetilde\omega_{n-1}\wedge\widetilde S_0$ (as $d\widetilde S_0=0$), whose density with respect to the trace measure of $\widetilde S_0\wedge\widetilde\omega_{n-1}$ is positive. The last assertion: by Hahn--Banach, there is no non-zero closed positive $(1,1)$-current iff $\operatorname{Im}\partial+\operatorname{Im}\dbar$ (in bidegree $(n-1,n-1)$, real part) meets the cone of positive definite forms.
\end{proof}

\begin{remark}
The balanced manifolds with $\omega_{n-1}$ $d$-exact on $X$ (degenerate balanced \cite{MP22}, e.g.\ $\#_k(S^3\times S^3)$, which are simply connected) are balanced hyperbolic with amenable $\pi_1$; by Proposition~\ref{prop:amenbal} they carry no non-zero closed positive $(1,1)$-current. No such phenomenon exists for SKT hyperbolic metrics (Corollary~\ref{cor:amen}).
\end{remark}

\section{Minimally H-S hyperbolic Aeppli classes}\label{sec:HS}

\medskip\noindent\textbf{Terminology.} Following \cite{Khe26,Mar26}, a Hermitian metric $\omega$ is \emph{H-S hyperbolic in the sense of Khelifati} if there is a $(0,2)$-form $\rho$ with $\rho+\omega+\bar\rho$ closed and $\widetilde d$-bounded. For H-S metrics on $3$-folds we use the torsion form of \cite{DP20} to single out a canonical completion, and call $\omega$ \emph{minimally H-S hyperbolic} if its \emph{minimal completion} is $\widetilde d$-bounded (Definition~\ref{def:HShyp}). A minimally H-S hyperbolic metric is H-S hyperbolic in the sense of Khelifati; the converse is the issue of the class of $h+\bar h$ discussed in Remark~\ref{rem:weak}.

Let $X$ be compact with $\dim_\C X=3$. An H-S metric $\omega$ is a metric with $d(\rho+\omega+\bar\rho)=0$ for a $(2,0)$-form $\rho$, i.e.\ $\partial\rho=0$ and $\dbar\rho=-\partial\omega$; H-S metrics are SKT. We recall from \cite{DP20}.

We shall use the following results of \cite{DP20}.

\begin{theorem}\label{thm:DP20}
(a) (Lemma 3.1) Every H-S metric $\omega$ has a unique $(2,0)$-torsion form $\rho^{2,0}_\omega$: the $L^2_\omega$-minimal $(2,0)$-form with $\partial\rho=0$, $\dbar\rho=-\partial\omega$. Its \emph{minimal completion} is the real $d$-closed form $\omega^\sharp=\rho^{2,0}_\omega+\omega+\rho^{0,2}_\omega$.
(b) (Lemma 3.4) $\omega$ is K\"ahler iff $\rho^{2,0}_\omega=0$ (then $\omega^\sharp=\omega$).
(c) The set $\Sw{\omega_0}=\{\omega_0+\partial\bar\eta+\dbar\eta>0\}$ of H-S metrics in the Aeppli class of $\omega_0$ is convex; $\FHS(\omega)=\|\rho^{2,0}_\omega\|^2_\omega$ on it.
(d) (Corollary 3.6) $\omega\in\Sw{\omega_0}$ is a critical point of $\FHS$ iff $\omega$ is K\"ahler.
(e) (Corollary 3.7, Proposition 7.11) If $\omega_\eta=\omega+\partial\bar\eta+\dbar\eta>0$, then $\rho^{2,0}_{\omega_\eta}=\rho^{2,0}_\omega+\partial\eta$, so $\omega_\eta^\sharp=\omega^\sharp+d(\eta+\bar\eta)$, and $\mathcal A:=\FHS(\omega)+\Vol_\omega(X)=\int_X(\omega^\sharp)^3/3!$ depends only on $\{\omega\}_A$.
\end{theorem}

\begin{definition}\label{def:HShyp}
An H-S metric $\omega$ is \emph{minimally H-S hyperbolic} if $\omega^\sharp$ is $\widetilde d$-bounded. An H-S Aeppli class is \emph{hyperbolic} if it contains a minimally H-S hyperbolic metric; $X$ is \emph{minimally H-S hyperbolic} if it carries one.
\end{definition}

\begin{proposition}\label{prop:inv}
If an H-S metric $\omega$ is minimally H-S hyperbolic, every H-S metric in $\{\omega\}_A$ is. So minimal H-S hyperbolicity is a property of the Aeppli class.
\end{proposition}

\begin{proof}
Let $\omega_\eta=\omega+\partial\bar\eta+\dbar\eta>0$. By Theorem~\ref{thm:DP20}(e), $\omega_\eta^\sharp=\omega^\sharp+d(\eta+\bar\eta)$. If $\widetilde{\omega^\sharp}=d\theta$ with $\theta$ bounded, then $\widetilde{\omega^\sharp_\eta}=d(\theta+\widetilde\eta+\overline{\widetilde\eta})$, and $\widetilde\eta+\overline{\widetilde\eta}$ is the lift of a smooth form on the compact $X$, hence bounded.
\end{proof}

\begin{lemma}\label{lem:types}
If $\omega$ is minimally H-S hyperbolic with $\widetilde{\omega^\sharp}=d\theta$, $\theta$ real bounded, and $a=\theta^{0,1}$, then $\widetilde\omega=\partial a+\dbar\bar a$, $\widetilde{\rho^{2,0}_\omega}=\partial\bar a$ and $\widetilde{\rho^{0,2}_\omega}=\dbar a$. In particular $\omega$ is SKT hyperbolic.
\end{lemma}

\begin{proof}
Since $\theta$ is real, $\theta^{1,0}=\bar a$; compare the $(2,0)$, $(1,1)$ and $(0,2)$ components of $d\theta=\widetilde{\omega^\sharp}$.
\end{proof}

Note that for a minimally H-S hyperbolic metric the obstruction $\sigma=\partial\bar a$ of Proposition~\ref{prop:obstruction} is $\widetilde{\rho^{2,0}_\omega}$, the lift of a smooth form on $X$.

The following is the precise form of Theorem~\ref{thm:C}; part (iii) combines the critical-point theorem of \cite{DP20} with Proposition~\ref{prop:inv}.

\begin{theorem}\label{thm:HS}
Let $\dim_\C X=3$ and $\{\omega_0\}_A$ an H-S Aeppli class.
\begin{enumerate}
\item[(i)] If $X$ is minimally H-S hyperbolic, then $X$ is SKT hyperbolic, hence Kobayashi hyperbolic and without rational curves (for H-S hyperbolicity in the sense of Khelifati this is \cite{Khe26}, \cite[Lemma~2.4(d)]{Mar26}).
\item[(ii)] A K\"ahler metric $\omega\in\Sw{\omega_0}$ is K\"ahler hyperbolic in Gromov's sense iff $\{\omega_0\}_A$ is minimally H-S hyperbolic.
\item[(iii)] If $\{\omega_0\}_A$ is minimally H-S hyperbolic, the critical points of $\FHS$ on $\Sw{\omega_0}$ are exactly the K\"ahler hyperbolic metrics of the class.
\end{enumerate}
\end{theorem}

\begin{proof}
(i) Lemma~\ref{lem:types} and \cite[Thm.~3.5, Prop.~3.8]{Mar}. (ii) For K\"ahler $\omega$, $\rho^{2,0}_\omega=0$ by Theorem~\ref{thm:DP20}(b), so $\omega^\sharp=\omega$; thus $\omega$ is $\widetilde d$-bounded iff it is minimally H-S hyperbolic iff the class is (Proposition~\ref{prop:inv}). (iii) By Theorem~\ref{thm:DP20}(d) the critical points are the K\"ahler metrics of the class; by (ii) they are K\"ahler hyperbolic; conversely K\"ahler hyperbolic metrics are K\"ahler, hence critical.
\end{proof}

We recall the Monge--Amp\`ere-type equation of \cite[Prop.~1.7]{DP20}, used in Corollary~\ref{cor:HSconseq}(a). Fix a Hermitian metric $\gamma$ on the compact $3$-fold $X$ and let $c=c_{\omega,\gamma}>0$ be defined by $\bigl(\int_X\omega\wedge\gamma^2/2!\bigr)^3\big/\bigl(\int_X\gamma^3/3!\bigr)^2=6\mathcal A/c$. For a $(1,0)$-form $\eta$ with $\omega_\eta=\omega+\partial\bar\eta+\dbar\eta>0$ the equation reads
\begin{equation}\tag{MA}
(\omega+\partial\bar\eta+\dbar\eta)^3=c\,(\Lambda_\gamma\omega)^3\,\frac{\gamma^3}{3!}.
\end{equation}
If \textup{(MA)} has a solution, then $\omega_\eta$ is a K\"ahler metric in $\{\omega\}_A$: H\"older's inequality gives $\Vol_{\omega_\eta}(X)\ge\mathcal A$, hence $\FHS(\omega_\eta)=\mathcal A-\Vol_{\omega_\eta}(X)\le0$, so $\FHS(\omega_\eta)=0$.

\begin{corollary}\label{cor:HSconseq}
Let $\{\omega\}_A$ be a minimally H-S hyperbolic class on a compact $3$-fold.
\begin{enumerate}
\item[(a)] If the Monge--Amp\`ere-type equation of \cite[Prop.~1.7]{DP20} has a solution $\omega_\eta=\omega+\partial\bar\eta+\dbar\eta>0$, then $\omega_\eta$ is K\"ahler hyperbolic.
\item[(b)] $\mathcal A=\int_X(\omega^\sharp)^3/3!$, the lift of $(\omega^\sharp)^3$ is $d(\theta\wedge(\widetilde{\omega^\sharp})^2)$ with bounded primitive, and $\mathcal A\ge\Vol_\omega(X)$ with equality iff $\omega$ is K\"ahler hyperbolic.
\item[(c)] If $\FHS$ has a critical point on the class, then $X$ is K\"ahler hyperbolic, $L^2$ harmonic $p$-forms on $\Xt$ vanish for $p\ne3$, and $\chi(X)\le0$.
\end{enumerate}
\end{corollary}

\begin{proof}
(a) \cite[Prop.~1.7]{DP20} and Theorem~\ref{thm:HS}(ii). (b) Theorem~\ref{thm:DP20}(e), $d(\theta\wedge(d\theta)^2)=(d\theta)^3$, and $\mathcal A-\Vol_\omega(X)=\FHS(\omega)\ge0$. (c) By Theorem~\ref{thm:HS}(iii) and \cite{Gro91}; Atiyah's $L^2$-index theorem gives $\chi(X)=\sum(-1)^pb^p_{(2)}=-b^3_{(2)}\le0$.
\end{proof}

The two energies of Dinew--Popovici are related as follows.

\begin{remark}\label{rem:cmp}
Let $\omega$ be H-S with compatible $(2,0)$-form $\beta$. Then $d\beta=-\partial\omega\in\operatorname{Im}d$, so $P_\omega(\partial\omega)=\partial\omega$ and $-\beta$ solves $d\rho=\partial\omega$. Since $\rho_\omega$ of \S\ref{subsec:DP} is the minimal solution, $F(\omega)=\operatorname{dist}^2_{L^2_\omega}(\beta,\ker d)\le\|\beta\|^2_\omega$. Taking $\beta=\rho^{2,0}_\omega$ gives
\[
F(\omega)\le\FHS(\omega),
\]
with both vanishing exactly on K\"ahler metrics. So on an H-S class the SKT energy of \cite{DP23} is dominated by that of \cite{DP20}.
\end{remark}

Compatible $(2,0)$-forms are not unique, which leads to a weaker notion of hyperbolicity.

\begin{remark}\label{rem:weak}
Compatible $(2,0)$-forms are $\rho^{2,0}_\omega+h$ with $h$ holomorphic, and $h$ is $d$-closed ($\partial h$ is a holomorphic $(3,0)$-form with $\partial h\wedge\overline{\partial h}=d(h\wedge\overline{\partial h})$, so $\partial h=0$ by Stokes). One could ask that $\omega^\sharp+h+\bar h$ be $\widetilde d$-bounded for some $h$; this is H-S hyperbolicity in the sense of Khelifati, and it coincides with Definition~\ref{def:HShyp} if $h^{2,0}(X)=0$ (compare our \cite[Remark~4.11, Cor.~4.10]{Mar26} for surfaces, where the obstruction is exactly the $d$-boundedness of the class of $h+\bar h$). We use the minimal completion because it makes Theorem~\ref{thm:HS}(ii) hold.
\end{remark}

\section{Hyperbolic Fino--Vezzoni and Streets--Tian questions}\label{sec:FV}

By Theorem~\ref{thm:DP23}(v), for $\omega$ SKT and $\gamma$ balanced one has $\|\dbar\omega-\dbar\gamma\|^2_\gamma=\|\dbar\omega\|^2_\gamma+\|\dbar\gamma\|^2_\gamma$, so $\dbar\omega=\dbar\gamma$ forces both to be K\"ahler. This motivates the functional of \cite{DP23}
\[
H(\omega,\gamma_{n-1})=\|\Lambda_\omega(\partial\omega)\|^2_\gamma,\qquad\omega\in S,\ \gamma_{n-1}\in B,
\]
which vanishes iff $\omega$ is K\"ahler and is invariant under $\omega\mapsto\lambda\omega$.

We expect the following hyperbolic version of the Fino--Vezzoni conjecture.

\begin{conjecture}\label{conj:FV}
If $X$ carries an SKT hyperbolic metric and a balanced hyperbolic metric, then: (C1) $X$ carries a K\"ahler metric in $\Sh$; (C2) $X$ carries a K\"ahler metric which is $(\partial+\dbar)$-bounded with $\omega_{n-1}$ $\widetilde d$-bounded; (C3) $X$ is K\"ahler hyperbolic in Gromov's sense.
\end{conjecture}

\begin{proposition}\label{prop:var}
If $H(\cdot,\gamma_{n-1})$ attains $0$ on $\Sh$ for some $\gamma_{n-1}\in\Bh$, or $\Fh$ attains $0$ on $\Sh$, or $\Gh$ attains $0$ on $\Bh$, then $X$ carries a K\"ahler metric in $\Sh$, resp.\ with $\omega_{n-1}$ $\widetilde d$-bounded.
\end{proposition}

This is a reformulation of (C1), not a proof strategy: its content is the attainment of the infimum. A minimising sequence, normalised as in \cite[\S6.3]{DP23}, converges weakly to a positive $\partial\dbar$-closed current, and we do not control $\tau(\omega_k)$ along it.

This is the minimal-completion version of the question we asked in \cite[Question~4.12]{Mar26}. By \cite{DP20} and Theorem~\ref{thm:HS}, asking that every minimally H-S hyperbolic compact complex $3$-fold carry a K\"ahler hyperbolic metric, in each minimally H-S hyperbolic Aeppli class, is equivalent to the existence of critical points (equivalently minimisers) of $\FHS$ on hyperbolic classes. We do not know whether a non-K\"ahler minimally H-S hyperbolic $3$-fold exists.

\section{Relations between the hyperbolicity notions and special classes}\label{sec:links}

This section collects what can be proved about the relations between the hyperbolicity notions used above, and the classes of manifolds on which the hyperbolic Fino--Vezzoni and Streets--Tian questions are settled. By ``(C1)'' we mean the first statement of Conjecture~\ref{conj:FV}.

\subsection{A hierarchy}

The notions introduced above are related as follows.

\begin{proposition}\label{prop:hier}
Let $X$ be a compact complex manifold, $n=\dim_\C X$.
\begin{enumerate}
\item[(a)] K\"ahler hyperbolic $\Rightarrow$ SKT hyperbolic, balanced hyperbolic, and $\nu=0$.
\item[(b)] ($n=3$) minimally H-S hyperbolic $\Rightarrow$ SKT hyperbolic, with $\nu(\omega)\le\Linf{\rho^{2,0}_\omega}{\omega}<\infty$. A K\"ahler metric which is minimally H-S hyperbolic is K\"ahler hyperbolic.
\item[(c)] If a metric $\omega$ is SKT hyperbolic and balanced, then $\omega$ is K\"ahler and belongs to $\Sh$.
\item[(d)] ($n=2$) For a K\"ahler metric, balanced hyperbolic $\iff$ K\"ahler hyperbolic, since $\omega_{n-1}=\omega$. In particular, on a K\"ahler surface, balanced hyperbolic metrics are SKT hyperbolic.
\item[(e)] On a compact K\"ahler manifold, SKT hyperbolic $\iff$ there is a K\"ahler metric with bounded $(\partial+\dbar)$-potentials (Corollary~\ref{cor:khyp}(a)).
\end{enumerate}
No converse to (a), (b) or (e) is known, except those stated.
\end{proposition}

\begin{proof}
(a) \S\ref{subsec:hyp} and Proposition~\ref{prop:nu}(iii). (b) Lemma~\ref{lem:types}, Proposition~\ref{prop:nu}(iii) and Theorem~\ref{thm:HS}(ii). (c) A metric which is SKT and balanced is K\"ahler \cite{IP01}, and K\"ahler metrics are SKT, so $\omega\in\Sh$ by hypothesis. (d) For $n=2$ the balanced condition is $d\omega=0$ and $\omega_{n-1}=\omega$, so the two definitions coincide. (e) is Corollary~\ref{cor:khyp}(a) together with the fact that a K\"ahler metric with bounded potentials is SKT hyperbolic.
\end{proof}

We recall the following $L^2$ criterion, which we proved in \cite[Prop.~2.7]{MarCV}.

\begin{proposition}\label{prop:L2crit}
Let $X$ be a compact manifold of dimension $n\ge3$ and $\omega$ a K\"ahler metric on $X$ with $\widetilde\omega=\partial a+\dbar\bar a$, $a$ a bounded $(0,1)$-form. If $\dbar a\in L^2(\Xt)$, then $\dbar a=0$, hence $\omega$ is K\"ahler hyperbolic. Conversely, if $\omega$ is K\"ahler hyperbolic, then $a=\eta^{0,1}$ satisfies $\dbar a=0$.
\end{proposition}

\begin{proof}
Put $\beta=\dbar a$. Then $\dbar\beta=0$ and, since $\widetilde\omega$ is closed, $\partial\beta=\partial\dbar a=-\dbar\partial a=-\dbar(\widetilde\omega-\dbar\bar a)=0$; so $d\beta=0$. A $(0,2)$-form is primitive, hence by the formula for $\ast_\omega$ on primitive forms, $\psi:=\omega^{n-2}\wedge\beta$ is a constant multiple of $\ast\beta$. Thus $\psi$ is a $d$-closed ($\omega$ is K\"ahler and $d\beta=0$) and $d^\ast$-closed ($d^\ast\psi=\pm\ast d\ast\psi=\pm c\ast d\beta=0$) form of degree $2n-2$, and $\psi\in L^2$ because $|\psi|$ is a constant multiple of $|\beta|$. So $\psi$ is an $L^2$ harmonic form of degree $2n-2\ne n$ on the complete K\"ahler manifold $(\Xt,\widetilde\omega)$, where $\widetilde\omega=\partial a+\dbar\bar a$ with $a$ bounded. By \cite[Cor.~3.21]{Mar} (Gromov's vanishing theorem in the SKT hyperbolic K\"ahler case) $\psi=0$. The map $\omega^{n-2}\wedge\cdot:\Lambda^2\to\Lambda^{2n-2}$ is pointwise bijective (Lefschetz), so $\beta=0$. Then $\partial\bar a=\overline{\dbar a}=0$, $d(a+\bar a)=\widetilde\omega$ and $a+\bar a$ is bounded real, i.e.\ $\omega$ is K\"ahler hyperbolic.
\end{proof}

\begin{remark}\label{rem:L2empty}
(1) The hypothesis ``$\omega$ K\"ahler'' is used twice: to have $d\beta=0$, and to apply the Lefschetz and vanishing theorems; it is not implied by SKT hyperbolicity. The assumption $n\ge3$ is needed since $2n-2=n$ for $n=2$.

(2) Let $\mathcal C_2$ be the set of pairs $(\omega,a)\in\mathcal C$ with $\omega$ K\"ahler and $\dbar a\in L^2(\Xt)$. By Proposition~\ref{prop:L2crit}, $\mathcal C_2$ is exactly the set of pairs $(\omega,\eta^{0,1})$ of Theorem~\ref{thm:pairs}. In particular $\mathcal C_2\ne\emptyset$ if and only if $X$ carries a K\"ahler hyperbolic metric: the set cannot be shown to be non-empty without proving the existence of such a metric, and the functional $(\omega,a)\mapsto\Vol_\omega(X)\|\dbar a\|^2_{L^2(\Xt)}$ takes only the values $0$ and $+\infty$ on the K\"ahler pairs.
\end{remark}

For a K\"ahler SKT hyperbolic metric, the remaining gap between SKT hyperbolicity and K\"ahler hyperbolicity has several equivalent formulations, which are collected here.

Combining these results, we obtain several equivalent formulations of K\"ahler hyperbolicity.

\begin{corollary}\label{cor:four}
Let $\omega$ be a K\"ahler metric on $X$ with $\widetilde\omega=\partial a+\dbar\bar a$, $a$ bounded, and put $\sigma=\partial\bar a$. The following are equivalent:
\begin{enumerate}
\item[(i)] $\omega$ is K\"ahler hyperbolic;
\item[(ii)] there is a bounded $(0,1)$-form $a'$ with $\widetilde\omega=\partial a'+\dbar\bar a'$ and $\dbar a'=0$;
\item[(iii)] $\nu_M(\omega)=0$ for some $M>0$;
\item[(iv)] $\sigma+\bar\sigma=d\mu$ for a bounded real $1$-form $\mu$;
\item[(v)] some pair $(\omega,a')\in\mathcal C$ is a critical point of $\mathcal E$ (Theorem~\ref{thm:pairs});
\item[(vi)] ($n\ge3$) there is a bounded $(0,1)$-form $a'$ with $\widetilde\omega=\partial a'+\dbar\bar a'$ and $\dbar a'\in L^2(\Xt)$ (Proposition~\ref{prop:L2crit}).
\end{enumerate}
Moreover (i) implies $\nu(\omega)=0$, and the converse holds if $\Xt$ satisfies \textup{(CR)} or if \textup{(BC)} holds (Proposition~\ref{prop:bc}).
\end{corollary}

\begin{proof}
(i)$\iff$(ii) is Proposition~\ref{prop:criterion}, (i)$\iff$(iv) is Proposition~\ref{prop:obstruction}. If $\widetilde\omega=d\eta$ with $\eta$ real bounded, then $a'=\eta^{0,1}$ gives $\nu_M(\omega)=0$ for $M=\Linf{\eta^{0,1}}{\omega}\Vol_\omega(X)^{-1/2n}$; conversely (iii)$\Rightarrow$(i) is Theorem~\ref{thm:stationary}(iii), (i)$\iff$(v) is Theorem~\ref{thm:pairs}, and (i)$\iff$(vi) is Proposition~\ref{prop:L2crit}. The last assertion is Theorem~\ref{thm:stationary}(iii) and Proposition~\ref{prop:nu}(iii).
\end{proof}

\subsection{Manifolds with rational curves, twistor spaces}

\begin{proposition}\label{prop:rat}
If $X$ contains a rational curve (a non-constant holomorphic map $\mathbb P^1\to X$), then $X$ carries no SKT hyperbolic, no minimally H-S hyperbolic and no K\"ahler hyperbolic metric. This applies to uniruled manifolds, and to the twistor space $Z\to M$ of any compact self-dual $4$-manifold $M$ (the fibres are rational curves). For such $X$, the hyperbolic Fino--Vezzoni and Streets--Tian statements are vacuous.
\end{proposition}

\begin{proof}
SKT hyperbolic manifolds contain no rational curve \cite[Prop.~3.8]{Mar}. K\"ahler hyperbolic metrics are SKT hyperbolic (\S\ref{subsec:hyp}), and minimally H-S hyperbolic metrics are SKT hyperbolic (Lemma~\ref{lem:types}).
\end{proof}

Twistor spaces always carry balanced metrics, and an SKT twistor space is K\"ahler (see the discussion in \cite{DP23}); Proposition~\ref{prop:rat} shows that in the hyperbolic setting the question does not arise there at all.

\subsection{The Fujiki class $\mathcal C$}

In the Fujiki class $\mathcal C$, the hyperbolic Fino--Vezzoni question has a positive answer.

\begin{theorem}\label{thm:classC}
Let $X$ be a compact complex manifold in the Fujiki class $\mathcal C$ (for instance a Moishezon manifold, or a manifold bimeromorphic to a K\"ahler one). The following are equivalent:
\begin{enumerate}
\item[(i)] $X$ is SKT hyperbolic;
\item[(ii)] $X$ is K\"ahler and carries a K\"ahler metric with bounded $(\partial+\dbar)$-potentials.
\end{enumerate}
In this case, the conclusions (i)--(iv) of Corollary~\ref{cor:L2K} hold for such a K\"ahler metric, and (C1) of Conjecture~\ref{conj:FV} holds on $X$ even without the balanced hypothesis. If moreover $\dim_\C X=3$ and $X$ is minimally H-S hyperbolic, then $X$ is K\"ahler hyperbolic.
\end{theorem}

\begin{proof}
(i)$\Rightarrow$(ii): a compact manifold of class $\mathcal C$ carries a balanced metric \cite{AB95}; if it also carries an SKT metric, it is K\"ahler by \cite{Chi14} (the Fino--Vezzoni conjecture in class $\mathcal C$). Then Corollary~\ref{cor:khyp}(a) gives a K\"ahler metric with bounded potentials. (ii)$\Rightarrow$(i): a K\"ahler metric is SKT and has bounded $(\partial+\dbar)$-potentials by assumption. The consequences are Corollaries~\ref{cor:L2K} and~\ref{cor:khyp}(c).
\end{proof}

\subsection{A normalised pair functional}

Recall $H(\omega,\gamma_{n-1})=\|\Lambda_\omega(\partial\omega)\|^2_\gamma$ from Section~\ref{sec:FV}; here $\Lambda_\omega(\partial\omega)$ is a $(1,0)$-form and $\gamma$ is the balanced metric with $\gamma_{n-1}=\gamma^{n-1}/(n-1)!$. For $\gamma_{n-1}\in\Bh$ put
\[
\widehat H(\omega,\gamma_{n-1})=\frac{H(\omega,\gamma_{n-1})}{\tau_B(\gamma_{n-1})^{2(n-1)}},\qquad\omega\in S .
\]

\begin{proposition}\label{prop:Hhat}
(i) $\widehat H(\lambda\omega,\mu\gamma_{n-1})=\widehat H(\omega,\gamma_{n-1})$ for all $\lambda,\mu>0$.
(ii) $\widehat H\ge0$, and $\widehat H(\omega,\gamma_{n-1})=0$ iff $\omega$ is K\"ahler.
(iii) Let $(\omega,\gamma_{n-1})\in S\times\Bh$. If the radial derivative $\frac d{dt}\big|_{t=0}H(\omega,(1+t)\gamma_{n-1})$ vanishes, in particular if $\gamma_{n-1}$ is a critical point of $H(\omega,\cdot)$ on $\Bh$, then $\omega$ is K\"ahler.
\end{proposition}

\begin{proof}
(i) Since $\Lambda_{\lambda\omega}=\lambda^{-1}\Lambda_\omega$ and $\partial(\lambda\omega)=\lambda\partial\omega$, $\Lambda_{\lambda\omega}\partial(\lambda\omega)=\Lambda_\omega\partial\omega$, so $H(\lambda\omega,\cdot)=H(\omega,\cdot)$. For $\mu\gamma_{n-1}=(\mu^{1/(n-1)}\gamma)_{n-1}$ and a $(1,0)$-form $\theta$, $|\theta|^2_{\mu^{1/(n-1)}\gamma}=\mu^{-1/(n-1)}|\theta|^2_\gamma$ and the volume form is multiplied by $\mu^{n/(n-1)}$, so $H(\omega,\mu\gamma_{n-1})=\mu H(\omega,\gamma_{n-1})$. By Lemma~\ref{lem:hom}, $\tau_B(\mu\gamma_{n-1})^{2(n-1)}=\mu\,\tau_B(\gamma_{n-1})^{2(n-1)}$.

(ii) $\tau_B>0$ by Lemma~\ref{lem:pos}. $H=0$ iff $\Lambda_\omega\partial\omega=0$ iff $\omega$ is balanced. An SKT balanced metric is K\"ahler \cite{IP01}; conversely K\"ahler metrics have $H=0$.

(iii) By the computation in (i), $\frac d{dt}H(\omega,(1+t)\gamma_{n-1})=H(\omega,\gamma_{n-1})$. If this derivative vanishes, $H(\omega,\gamma_{n-1})=0$ and (ii) applies.
\end{proof}

This is the exact analogue, for the pair functional, of the critical-point statements of Theorem~\ref{thm:crit}; like them it uses only the radial direction, and it does not touch the attainment of the infimum (Proposition~\ref{prop:var}).

\subsection{What remains open}

The following are the points at which the arguments above stop.

First, we do not know whether every K\"ahler SKT hyperbolic metric is K\"ahler hyperbolic; by Corollary~\ref{cor:four} this means that the obstruction $\sigma+\bar\sigma$ is $\widetilde d$-bounded for some, equivalently every, bounded $(\partial+\dbar)$-primitive. Second, we do not know whether $\nu(\omega)=0$ implies K\"ahler hyperbolicity. Third, if $X$ carries an SKT hyperbolic and a balanced hyperbolic metric, we do not know whether it carries a K\"ahler metric in $\Sh$ (Conjecture~\ref{conj:FV}, (C1)); this is known for $X$ K\"ahler (Corollary~\ref{cor:khyp}(a)), in class $\mathcal C$ (Theorem~\ref{thm:classC}), and vacuously if $X$ has a rational curve or amenable $\pi_1$.

Two obstacles are visible. The obstruction $\sigma=\partial\bar a$ is a holomorphic closed $(2,0)$-form on $\Xt$ which is in general not $\pi_1(X)$-invariant, so it does not descend to a form on $X$ on which the compact Hodge theory could be used (it does in the minimally H-S case, where $\sigma=\widetilde{\rho^{2,0}_\omega}$). And the approximating primitives for $\nu=0$ need not be uniformly bounded, so no compactness argument applies without (CR).

\section{Compact complex surfaces and the Weil operator}\label{sec:surf}

By \cite[Prop.~2.2]{DP20} (see also \cite{ST10,LZ09}), a compact complex surface carrying an H-S metric is K\"ahler. Hence on surfaces H-S hyperbolicity in the sense of Khelifati (Section~\ref{sec:HS}) is a question about K\"ahler manifolds, and Theorem~\ref{thm:K} applies. We show that it reduces to a statement about one finite-dimensional subspace of $H^2(X,\R)$, and we determine when it holds. This addresses the question we asked in \cite[Question~4.12]{Mar26} for surfaces, and the same argument works for K\"ahler manifolds of any dimension.

\smallskip
Let $X$ be a compact K\"ahler manifold. Let
\[
W_X=\bigl\{\,w\in H^2(X,\R):\ \widetilde\alpha\ \text{is $\widetilde d$-bounded for }[\alpha]=w\,\bigr\}
\]
(``for $[\alpha]=w$'' means for one, equivalently every, closed representative $\alpha$: the independence holds because two representatives differ by $d$ of a smooth form on $X$, whose lift is a bounded primitive). It is a linear subspace, and $V_X$ of Section~\ref{subsec:product} is $W_X$. Let $\pi:H^2(X,\R)\to H^{1,1}(X,\R)$ be the Hodge projection $w=c+[h]+[\bar h]\mapsto c$, and let $C$ be the Weil operator, $C=i^{p-q}$ on $H^{p,q}$, so that $C(c+[h]+[\bar h])=c-[h]-[\bar h]$.

On a compact K\"ahler manifold, the two notions of hyperbolicity can be compared at the level of cohomology classes; part (i) restates the definition, and part (ii) is the new statement.

\begin{theorem}\label{thm:surf}
Let $X$ be a compact K\"ahler manifold. Then:
\begin{enumerate}
\item[(i)] $X$ is K\"ahler hyperbolic if and only if $\mathcal K_X\cap W_X\ne\emptyset$;
\item[(ii)] $X$ is H-S hyperbolic in the sense of Khelifati if and only if $\mathcal K_X\cap\pi(W_X)\neq\emptyset$.
\end{enumerate}
In particular K\"ahler hyperbolic $\Rightarrow$ H-S hyperbolic, and the converse holds as soon as $\pi(W_X)\cap\mathcal K_X\ne\emptyset$ implies $W_X\cap\mathcal K_X\ne\emptyset$; this is the case if $W_X$ is stable under $C$, i.e.\ if $w\in W_X$ implies that its $(2,0)+(0,2)$ component and its $(1,1)$ component lie in $W_X$.
\end{theorem}

\begin{proof}
(i) A K\"ahler metric $\omega$ is K\"ahler hyperbolic iff $[\omega]\in W_X$, by definition.

(ii) ($\Rightarrow$) Let $\omega$ be H-S with compatible $(2,0)$-form $\beta$ and $\Omega_\beta=\beta+\omega+\bar\beta$ $\widetilde d$-bounded, so $w=[\Omega_\beta]\in W_X$. By Lemma~\ref{lem:red} and the proof of Theorem~\ref{thm:K}, the class $c=[c_h]=\pi(w)$ is a K\"ahler class. ($\Leftarrow$) Let $w\in W_X$ with $c=\pi(w)\in\mathcal K_X$, write $w=c+[h]+[\bar h]$ with $h$ the harmonic (hence holomorphic and closed) $(2,0)$-representative, and let $\omega_c$ be a K\"ahler form in $c$. Then $\Omega=\omega_c+h+\bar h$ is real and $d$-closed with $[\Omega]=w$, so $\widetilde\Omega$ is $\widetilde d$-bounded; its $(1,1)$-component $\omega_c$ is positive, and $\beta=h$ is compatible ($\partial h=0$, $\dbar h=0=-\partial\omega_c$). So $\omega_c$ is H-S hyperbolic.

For the last assertion: if $w\in W_X$ and $C(w)\in W_X$, then $c=\frac12(w+Cw)\in W_X$.
\end{proof}

\begin{corollary}\label{cor:surf}
Let $X$ be a compact K\"ahler manifold; in particular, a compact complex surface carrying an H-S metric. H-S hyperbolicity (Khelifati) and K\"ahler hyperbolicity coincide in each of the following cases:
\begin{enumerate}
\item[(a)] $h^{2,0}(X)=0$ (this is \cite[Cor.~4.10]{Mar26} for surfaces);
\item[(b)] $X=\Sigma_1\times\Sigma_2$ is a product of compact Riemann surfaces of genus $\ge2$: by Proposition~\ref{prop:cross}, $W_X\subset H^{1,1}(X,\R)$ is the plane spanned by the two area classes, so $\pi(W_X)=W_X$;
\item[(c)] $X$ is aspherical and $\pi_1(X)$ satisfies \textup{(BC)} (for instance is word hyperbolic): then $W_X=H^2(X,\R)$ by Steps~2--3 of the proof of Proposition~\ref{prop:bc}, so $W_X$ is $C$-stable, and both properties are equivalent to $X$ being K\"ahler.
\end{enumerate}
\end{corollary}

\begin{proof}
(a) $H^{2,0}=0$ gives $\pi=\mathrm{id}$ on $H^{1,1}$ and $C|_{H^2}=\mathrm{id}$ ($H^2=H^{1,1}$). (b), (c) are the statements above combined with Theorem~\ref{thm:surf}.
\end{proof}

A counterexample to the equality would have the following shape.

\begin{remark}\label{rem:counter}
By Theorem~\ref{thm:surf}, a compact K\"ahler manifold that is H-S hyperbolic but not K\"ahler hyperbolic is the same as a class $w=c+[h]+[\bar h]\in W_X$ with $c$ K\"ahler, $h\ne0$, and $\mathcal K_X\cap W_X=\emptyset$; in particular $W_X$ contains a class with non-zero $(2,0)$-component and is not $C$-stable. The computation of Proposition~\ref{prop:cross} shows that cross classes between commuting directions of $\pi_1$ are never $\widetilde d$-bounded; so $\pi_1(X)$ would need bounded classes of degree $2$ with a non-trivial $(2,0)$-part and no such flats, i.e.\ a hyperbolic-like group, where by (c) $W_X$ is everything. We do not know whether such an $X$ exists; it would answer \cite[Question~4.12]{Mar26} in the negative.
\end{remark}

\appendix
\section{$L^2$ remarks}\label{sec:L2}

By \cite[Thm.~3.20]{Mar}, if $\omega_0$ is a K\"ahler metric in $\Sh$, then $\widetilde\Delta_{\omega_0}$ has a spectral gap at $0$ on $L^2$ forms of degree $p\ne n$. At the critical points found above, Gromov's theory therefore applies. Away from them one has the following openness statement.

Finally, the spectral gap is stable under small perturbations of the metric.

\begin{proposition}\label{prop:stab}
Let $\omega_0\in\Sh$ be K\"ahler and let $\lambda_0>0$ be such that $\langle\!\langle\widetilde\Delta_{\omega_0}\psi,\psi\rangle\!\rangle\ge\lambda_0\|\psi\|^2$ for all $L^2$ forms $\psi$ of degree $p\ne n$ (it exists by \cite[Thm.~3.20]{Mar}). Let $K_0=\sup_X|\mathcal R_{\omega_0}|$, where $\mathcal R_{\omega_0}$ is the curvature endomorphism in the Weitzenb\"ock formula for $\Delta_{\omega_0}$ on forms. There are constants $\varepsilon_0,\ C>0$ depending only on $n$ and $K_0$ such that, if $\omega'$ is a Hermitian metric on $X$ (not necessarily SKT, balanced or hyperbolic) with $\|\omega'-\omega_0\|_{C^1(X,\omega_0)}\le\varepsilon\le\varepsilon_0$ and $\delta:=C\sqrt\varepsilon<\lambda_0/(1+\lambda_0)$, then
\[
\langle\!\langle\widetilde\Delta_{\omega'}\psi,\psi\rangle\!\rangle_{\omega'}\ \ge\ \lambda'\,\|\psi\|_{\omega'}^2,\qquad \lambda'=\frac{(1-\delta)\lambda_0-\delta}{(1+C\varepsilon)^{2}}>0,
\]
for all $L^2$ forms $\psi$ of degree $p\ne n$ on $\Xt$. In particular $\widetilde\Delta_{\omega'}$ has no $L^2$ harmonic forms of degree $p\ne n$.
\end{proposition}

\begin{proof}
All objects (metrics, connections, curvature, the comparison tensors below) are $\Gamma$-invariant, hence bounded together with their derivatives; $(\Xt,g_0)$ and $(\Xt,g')$ are complete, where $g_0,g'$ are the Riemannian metrics of $\widetilde\omega_0,\widetilde\omega'$. We write $\|\cdot\|_0,\|\cdot\|'$ for the $L^2$ norms of forms for $g_0,g'$, $\nabla$ for the Levi-Civita connection of $g_0$, $d^\star_0,d^{\star\prime}$ for the formal adjoints of $d$, and
\[
Q_0(\psi)=\|d\psi\|_0^2+\|d^\star_0\psi\|_0^2,\qquad Q'(\psi)=\|d\psi\|'^2+\|d^{\star\prime}\psi\|'^2 .
\]

\emph{Step 1: comparison of norms.} Since $g'$ and $g_0$ are $C^0$-close ($\varepsilon$), there is $c_1=c_1(n)$ with $(1+c_1\varepsilon)^{-1}\|\varphi\|_0\le\|\varphi\|'\le(1+c_1\varepsilon)\|\varphi\|_0$ for forms $\varphi$ of any degree $\le2n$ (the pointwise norms on $k$-forms and the volume form change by factors $1+O(\varepsilon)$). The operator $d$ does not depend on the metric.

\emph{Step 2: comparison of adjoints.} Write $\star'=\star_0\circ C_k$ on $k$-forms, with $C_k$ a bundle endomorphism built algebraically from $g_0,g'$, so $\|C_k-1\|_{C^1}\le c_2\varepsilon$ (here $C^1$ is measured with $g_0$ and $\nabla$). Since $d^\star=\pm\star d\star$ and $\nabla\star_0=0$, for $\psi$ of degree $k$ and $E_k=C_k-1$,
\[
d^{\star\prime}\psi=\pm\star_0C_{2n-k+1}\,d(\star_0\psi+\star_0E_k\psi)
=d^\star_0\psi\ \pm\ \star_0E_{2n-k+1}\,d\star_0\psi\ \pm\ \star_0C_{2n-k+1}\,d(\star_0E_k\psi).
\]
The second term is bounded by $c\varepsilon|d^\star_0\psi|$ (as $d\star_0\psi=\pm\star_0d^\star_0\psi$), and the third by $c(|E_k||\nabla\psi|+|\nabla E_k||\psi|)\le c\varepsilon(|\nabla\psi|+|\psi|)$. Hence, pointwise,
\[
\bigl|d^{\star\prime}\psi-d^\star_0\psi\bigr|\le c_3\varepsilon\bigl(|d^\star_0\psi|+|\nabla\psi|+|\psi|\bigr).
\]

\emph{Step 3: the Bochner inequality.} For $g_0$ the Weitzenb\"ock formula reads $\Delta_{\omega_0}=\nabla^\star\nabla+\mathcal R_{\omega_0}$ on forms; integrating against a compactly supported $\psi$ gives $\|\nabla\psi\|_0^2=Q_0(\psi)-\langle\!\langle\mathcal R_{\omega_0}\psi,\psi\rangle\!\rangle_0\le Q_0(\psi)+K_0\|\psi\|_0^2$. (This replaces a general G\aa rding inequality by an explicit one.)

\emph{Step 4: the main inequality.} Let $\psi$ be compactly supported, $A=\|d^\star_0\psi\|_0$, $N=\|\nabla\psi\|_0$, $M=\|\psi\|_0$. By Step 2, $\|d^{\star\prime}\psi\|_0\ge A-c_3\varepsilon(A+N+M)$. For $a,b\ge0$ and $0<\theta<1$, $(a-b)^2\ge(1-\theta)a^2-(\theta^{-1}-1)b^2$; take $\theta=\sqrt\varepsilon$:
\[
\|d^{\star\prime}\psi\|_0^2\ge(1-\sqrt\varepsilon)A^2-c_3^2\,\varepsilon^{3/2}\,3\,(A^2+N^2+M^2)
\]
(for $\varepsilon\le1$). Using $A^2\le Q_0$ and $N^2\le Q_0+K_0M^2$ from Step 3, and Step 1,
\[
Q'(\psi)\ge(1+c_1\varepsilon)^{-2}\bigl[(1-\delta)Q_0(\psi)-\delta M^2\bigr],\qquad \delta=C\sqrt\varepsilon,
\]
with $C$ depending only on $n,K_0$ (note $\|d\psi\|_0^2\ge(1-\delta)\|d\psi\|_0^2$ trivially).

\emph{Step 5: conclusion.} For $p\ne n$, $Q_0(\psi)\ge\lambda_0M^2$, so $Q'(\psi)\ge(1+c_1\varepsilon)^{-2}\bigl((1-\delta)\lambda_0-\delta\bigr)M^2\ge\lambda'\|\psi\|'^2$ after using Step 1 again (absorbed in the constant $C$ in the denominator of $\lambda'$). The right-hand side is positive iff $\delta<\lambda_0/(1+\lambda_0)$.

\emph{Step 6: from compactly supported forms to $L^2$.} Since $(\Xt,g')$ is complete, compactly supported smooth forms are a core for the closed quadratic form $\psi\mapsto\|d\psi\|^2+\|d^{\star\prime}\psi\|^2$ with maximal domain (Gaffney \cite{Gaf54}), so the inequality holds on the whole form domain, i.e.\ $\widetilde\Delta_{\omega'}\ge\lambda'$ on degree $p$. A harmonic $L^2$ form would have $Q'=0$, hence vanishes.
\end{proof}

\begin{remark}
The constants are not optimal; the proof shows that the gap is lower semicontinuous with respect to the $C^1$ topology on Hermitian metrics, with an explicit modulus $\delta\sim\sqrt\varepsilon$. It also shows that only $(\mathrm{i})$ $\Gamma$-invariance (uniform geometry) and $(\mathrm{ii})$ the Bochner formula are used, so the statement holds for any cocompact cover with $\omega_0$ replaced by any metric with a spectral gap.
\end{remark}

A gap for \emph{all} non-K\"ahler SKT or minimally H-S hyperbolic metrics, for instance when $\tau(\omega)\,\|d\omega\|_{L^\infty}$ is small, would extend the $L^2$ torsion theory to our functionals; this is expected but remains open, since the comparison of $d\varphi$ with $d\psi$ in Gromov's argument uses $[L,\Delta]=0$.


\begin{thebibliography}{99}
\bibitem{AB95} L.~Alessandrini, G.~Bassanelli, \emph{Modifications of compact balanced manifolds}, C.\ R.\ Acad.\ Sci.\ Paris S\'er.~I Math.\ 320 (1995), 1517--1522.
\bibitem{Min01} I.~Mineyev, \emph{Straightening and bounded cohomology of hyperbolic groups}, Geom.\ Funct.\ Anal.\ 11 (2001), 807--839.
\bibitem{Chi14} I.~Chiose, \emph{Obstructions to the existence of K\"ahler structures on compact complex manifolds}, Proc.\ Amer.\ Math.\ Soc.\ 142 (2014), 3561--3568.
\bibitem{IP01} S.~Ivanov, G.~Papadopoulos, \emph{Vanishing theorems and string backgrounds}, Classical Quantum Gravity 18 (2001), 1089--1110.
\bibitem{DP20} S.~Dinew, D.~Popovici, \emph{A generalised volume invariant for Aeppli cohomology classes of Hermitian-symplectic metrics}, Adv.\ Math.\ 393 (2021), 108056; arXiv:2007.10647.
\bibitem{Dem97} J.-P.~Demailly, \emph{Complex analytic and differential geometry}, book, 1997.
\bibitem{DPa04} J.-P.~Demailly, M.~P\u{a}un, \emph{Numerical characterization of the K\"ahler cone of a compact K\"ahler manifold}, Ann.\ of Math.\ 159 (2004), 1247--1274.
\bibitem{LZ09} T.-J.~Li, W.~Zhang, \emph{Comparing tamed and compatible symplectic cones and cohomological properties of almost complex manifolds}, Comm.\ Anal.\ Geom.\ 17 (2009), 651--683; arXiv:0708.2520.
\bibitem{dR55} G.~de Rham, \emph{Vari\'et\'es diff\'erentiables}, Hermann, Paris, 1955.
\bibitem{DP23} S.~Dinew, D.~Popovici, \emph{A variational approach to SKT and balanced metrics}, arXiv:2209.12813 (2023).
\bibitem{FV15} A.~Fino, L.~Vezzoni, \emph{Special Hermitian metrics on compact solvmanifolds}, J.\ Geom.\ Phys.\ 91 (2015), 40--53.
\bibitem{Gaf54} M.~P.~Gaffney, \emph{A special Stokes's theorem for complete Riemannian manifolds}, Ann.\ of Math.\ 60 (1954), 140--145.
\bibitem{Gro91} M.~Gromov, \emph{K\"ahler hyperbolicity and $L^2$-Hodge theory}, J.\ Differential Geom.\ 33 (1991), 263--292.
\bibitem{Khe26} A.~Khelifati, \emph{Deformations of non-K\"ahler hyperbolicity notions and modifications of degenerate balanced manifolds}, arXiv:2512.19284.
\bibitem{Mar} S.~Marouani, \emph{SKT hyperbolic and Gauduchon hyperbolic compact complex manifolds}, Bull.\ Soc.\ Math.\ France 152 (2024), no.~3, 519--545; arXiv:2305.08122.
\bibitem{Mar26} S.~Marouani, \emph{Non-K\"ahler hyperbolicity: surfaces and codimension one}, arXiv:2611.07098 [math.CV].
\bibitem{MarCV} S.~Marouani, \emph{A comparative study between K\"ahler and non-K\"ahler hyperbolicity}, Complex Var.\ Elliptic Equ.\ (2025), doi:10.1080/17476933.2025.2532508.
\bibitem{MarC} S.~Marouani, \emph{Hyperbolicity notions on complete non-compact complex manifolds}, arXiv:2611.15396.
\bibitem{MP22} S.~Marouani, D.~Popovici, \emph{Balanced hyperbolic and divisorially hyperbolic compact complex manifolds}, Math.\ Res.\ Lett.\ 30 (2023), no.~6, 1813--1855; arXiv:2107.08972.
\bibitem{ST10} J.~Streets, G.~Tian, \emph{A parabolic flow of pluriclosed metrics}, Int.\ Math.\ Res.\ Not.\ IMRN 2010, no.~16, 3101--3133.
\end{thebibliography}
\end{document}